\documentclass[12pt,reqno]{amsart}
\usepackage[a4paper,margin=29mm]{geometry}
\usepackage[T1]{fontenc}
\usepackage{lmodern}
\usepackage{amsmath,amssymb,amsthm,mathtools,mathrsfs}
\usepackage{microtype}
\usepackage{needspace}
\usepackage{tikz-cd}
\usepackage{enumitem}
\usepackage{xcolor}
\usepackage[
  colorlinks=true,
  linkcolor=red,
  citecolor=blue,
  urlcolor=blue
]{hyperref}

\newtheorem{thmmain}{Theorem}

\newtheorem{propmain}[thmmain]{Proposition}
\newtheorem{conjmain}[thmmain]{Conjecture}

\newtheorem{proposition}{Proposition}[section]
\newtheorem{lemma}[proposition]{Lemma}

\newtheorem{corollary}[proposition]{Corollary}

\theoremstyle{definition}
\newtheorem{definition}[proposition]{Definition}

\theoremstyle{remark}
\newtheorem{remark}[proposition]{Remark}

\setlist[enumerate,1]{label=(\roman*),ref=(\roman*),leftmargin=2.3em,
  itemsep=.35em,topsep=.45em}
\numberwithin{equation}{section}
\allowdisplaybreaks[1]
\newcommand{\C}{\mathbb C}
\newcommand{\R}{\mathbb R}
\newcommand{\Q}{\mathbb Q}
\newcommand{\Z}{\mathbb Z}
\newcommand{\PP}{\mathbb P}
\newcommand{\V}{\mathbb V}
\newcommand{\W}{\mathbb W}
\newcommand{\M}{\mathcal M}
\newcommand{\Mb}{\overline{\M}}
\newcommand{\Db}{\check D}
\newcommand{\cF}{\mathcal F}
\newcommand{\cG}{\mathcal G}
\newcommand{\cH}{\mathcal H}
\newcommand{\cL}{\mathcal L}
\newcommand{\cR}{\mathcal R}
\newcommand{\cO}{\mathcal O}
\newcommand{\Endb}{\mathcal{E}\!\mathit{nd}\,}
\newcommand{\gh}{\mathfrak h}
\newcommand{\gn}{\mathfrak n}
\newcommand{\sm}{\mathrm{sm}}
\newcommand{\red}{\mathrm{red}}
\newcommand{\der}{\mathrm{der}}
\newcommand{\WP}{\mathrm{WP}}

\newcommand{\an}{\mathrm{an}}
\newcommand{\zar}[1]{\overline{#1}^{\,\mathrm{Zar}}}
\newcommand{\iso}{\xrightarrow{\ \sim\ }}
\newcommand{\dl}{d_{\log}}
\newcommand{\arxiv}[1]{\href{https://arxiv.org/abs/#1}{arXiv:#1}}
\DeclareMathOperator{\rk}{rk}
\DeclareMathOperator{\codim}{codim}
\DeclareMathOperator{\Sp}{Sp}
\DeclareMathOperator{\SO}{SO}
\DeclareMathOperator{\Lie}{Lie}
\DeclareMathOperator{\Gr}{Gr}
\DeclareMathOperator{\End}{End}
\DeclareMathOperator{\Hom}{Hom}

\DeclareMathOperator{\HL}{HL}
\DeclareMathOperator{\pr}{pr}
\DeclareMathOperator{\Span}{Span}
\DeclareMathOperator{\Spec}{Spec}
\DeclareMathOperator{\Res}{Res}

\title[Weil--Petersson totally geodesic loci in Calabi--Yau moduli]
{Weil--Petersson totally geodesic loci\\
 in moduli spaces of Calabi--Yau manifolds}

\author[T. Hu]{Tianzhi Hu}
\address{School of Mathematics and Statistics, Wuhan University, Wuhan, Hubei 430072, P.R. China}
\email{hutianzhi@whu.edu.cn}

\author[M. Shi]{Mai Shi}
\address{School of Mathematics and Statistics, Wuhan University, Wuhan, Hubei 430072, P.R. China}
\email{shimai@whu.edu.cn}

\author[C. Yu]{Chenglong Yu}
\address{Center for Mathematics and Interdisciplinary Sciences, Fudan University, Shanghai, P.R. China;
  Shanghai Institute for Mathematics and Interdisciplinary Sciences (SIMIS), Shanghai, P.R. China}
\email{yuchenglong@simis.cn}

\author[K. Zuo]{Kang Zuo}
\address{School of Mathematics and Statistics, Wuhan University, Wuhan, Hubei 430072, P.R. China;
  Shanghai Institute for Mathematics and Interdisciplinary Sciences (SIMIS), Shanghai, P.R. China;
  Institut f\"ur Mathematik, Johannes Gutenberg-Universit\"at Mainz, 55099 Mainz, Germany}
\email{zuok@uni-mainz.de}



\begin{document}
\begin{abstract}
Let $\mathcal M$ be a moduli space of polarized Calabi--Yau $n$-folds with level structure, where $n\geq3$,
  and assume that the derived group of its generic Mumford--Tate group is the full connected polarization group.
Shing-Tung Yau asked whether $\mathcal M$ contains only finitely many maximal proper algebraic subvarieties
  that are totally geodesic for the Weil--Petersson (WP) metric. We use Hodge theory to address this question.

We first give a Hodge-theoretic characterization of algebraic WP totally geodesic loci and prove that they are weakly special.
We show that the union of all WP totally geodesic complex submanifolds $S\subset\mathcal M$ with $0<\dim S<\dim\mathcal M$
  is not Zariski dense in $\mathcal M$.
Every maximal proper irreducible closed complex analytic subvariety whose smooth locus is WP totally geodesic is algebraic.
We also establish a uniform bound on the degrees of maximal algebraic WP loci.

For a smooth projective compactification $\overline{\mathcal M}$ of $\mathcal M$ with simple normal crossings boundary $\Delta$,
  let $(\overline E,\overline\theta)$ denote the logarithmic Higgs bundle associated with the Deligne canonical extension.
We prove Yau's finiteness conjecture provided that there exists such a compactification for which the logarithmic Kodaira--Spencer map
  $\overline\theta^{\,n,0}$ restricts to an isomorphism on the closure of every maximal algebraic WP locus in $\mathcal M$.
\end{abstract}
\maketitle

\section{Introduction}

For $2g-2+n>0$, let $\M_{g,n}$ denote the moduli space of smooth projective curves of genus $g$ with $n$ distinct marked points.
Serv\'an \cite[Theorem~1.1]{Servan} proved that positive-dimensional subvarieties
  of $\M_{g,n}$ that are totally geodesic for the Weil--Petersson (WP) metric are locally rigid.

Hu and Zuo \cite{HZ} and Hu, Li, Zhang and Zuo \cite{HLZZ} proved that every closed algebraic WP totally geodesic submanifold
  of $\M_{g,n}$ is also Teichm\"uller totally geodesic and that there are only finitely many such submanifolds.
Teichm\"uller geometry plays a central role in their proofs.

In this paper, we focus on WP totally geodesic submanifolds of moduli spaces of polarized Calabi--Yau manifolds.
The WP metric is determined by the curvature of the Hodge metric on the top Hodge line \cite{Tian,Todorov,Wang}; see \eqref{eq:metric} for the precise formula.
This motivates our approach to WP total geodesy through the theory of variations of Hodge structure (VHS),
  the Ax--Schanuel theorems for $\Z$PVHS \cite{MPT,BT}, and their applications to unlikely intersections \cite{BKU,BU}.

\begin{enumerate}
  \item \emph{Algebraicity.} Is a closed WP totally geodesic submanifold algebraic?

  \item \emph{Weak specialness.} Is every WP totally geodesic submanifold weakly special?

  \item \emph{Distribution.} Is the union of all proper WP totally geodesic submanifolds Zariski non-dense in the moduli space?

  \item \emph{Boundedness.} Are the degrees of maximal algebraic WP loci uniformly bounded?

  \item \emph{Finiteness.} Are there only finitely many maximal algebraic WP loci?
\end{enumerate}

\subsection{Background and notation}\label{sec:background}
Throughout the paper, a \textbf{Calabi--Yau $n$-fold} is a smooth connected projective variety $X$ over $\C$ of dimension $n\geq3$ such that
\[
  K_X\simeq\cO_X,\qquad H^j(X,\cO_X)=0\quad(0<j<n).
\]
Fix the polarization and impose full level-$N$ structure with $N\geq3$.
Let $\M$ be a smooth quasi-projective component of the moduli space of such polarized Calabi--Yau $n$-folds \cite{Viehweg}.
By Yau's theorem \cite{Yau}, the polarization determines a unique Ricci-flat K\"ahler metric on each fibre,
  which induces the \textbf{Weil--Petersson metric} on $\M$.

Primitive middle cohomology modulo torsion defines a polarized integral VHS $(\V_\Z,Q)$ on $\M$.
Write $F^\bullet$ for its Hodge filtration, $L=F^n$ for the top Hodge line
  and $(E,\theta)$ for the associated Higgs bundle, where $E^{p,q}=F^p/F^{p+1}$ for $p+q=n$.

For an irreducible algebraic subvariety $Z\subseteq\M$, let $G_Z$ be the generic
  Mumford--Tate group on $Z_{\sm}$ and $H_Z$ the connected algebraic monodromy group.
By Andr\'e's normality theorem \cite[\S~5, Theorem~1]{Andre},
\[
  H_Z=\bigl(\zar{\rho(\pi_1(Z_{\sm}))}\bigr)^\circ \triangleleft G_Z^{\der},\qquad \gh_Z=\Lie(H_{Z,\C}),
\]
where $\rho$ denotes the monodromy representation.
We use the same notation for the pullback VHS under an algebraic map $B\to\M$.
In particular, the two groups for $\M$ are $G_\M$ and $H_\M$.

\begin{definition}\label{def:data}
Let $G$ be a connected reductive group over $\Q$ and let
\[
  x\colon\mathbb S=\Res_{\C/\R}\mathbb G_m\longrightarrow G_\R, \qquad D_G=G(\R)^+\cdot x,
\]
where $G(\R)^+$ acts by conjugation.
The pair $(G,D_G)$ is a \textbf{connected Hodge datum} if the weight $x|_{\mathbb G_{m,\R}}$ is central
  and defined over $\Q$ and conjugation by $x(i)$ induces a Cartan involution of $G^{\mathrm{ad}}_\R$.

It is a \textbf{connected Shimura datum} if, in addition, $x$ projects nontrivially
  to every $\Q$-simple factor of $G^{\mathrm{ad}}$ and $\operatorname{Ad}\circ x$ induces a grading
\[
  \Lie(G_\C)=\mathfrak g^{-1,1}\oplus\mathfrak g^{0,0} \oplus\mathfrak g^{1,-1}.
\]
For an arithmetic subgroup $\Gamma_G\subset G(\Q)$ preserving $D_G$, the quotient $X_G=\Gamma_G\backslash D_G$ is a \textbf{Hodge variety}.
For a Shimura datum and a congruence subgroup $\Gamma_G$, it is a \textbf{connected Shimura variety} \cite{BailyBorel}, \cite[Definition~5.5]{MilneSV}.
\end{definition}

Let $x_\M$ be the Hodge morphism at a lift of a Hodge-generic point of $\M$.
The generic Hodge datum of $\V_\Z$ is $(G_\M,D_{G_\M})$, where $D_{G_\M}=G_\M(\R)^+\cdot x_\M$.
Choose an arithmetic subgroup $\Gamma_{G_\M}$ preserving $D_{G_\M}$ and containing the monodromy image.
The period map is
\begin{equation}\label{eq:periodmap}
  \Phi\colon\M^{\an}\longrightarrow X_{G_\M}=\Gamma_{G_\M}\backslash D_{G_\M}.
\end{equation}

For the notions of \textbf{Hodge special} and \textbf{weakly special} subvarieties
  of $\M$ associated with the period map $\Phi$, we refer to \cite[\S~4.4]{BKU}.
Both are closed algebraic subvarieties of $\M$ \cite{CDK,BKT}, \cite[\S~3.1]{KO}.
Equivalently, Hodge special subvarieties are maximal for fixed $G_Z$, and weakly special subvarieties are maximal for fixed $H_Z$ \cite[Lemmas~4.7--4.8]{BKU}.

A complex submanifold of $\M$ is \textbf{WP totally geodesic} if its tangent bundle is preserved along it by the Levi--Civita connection of the WP metric.
Throughout, we only consider positive-dimensional subvarieties and submanifolds of $\M$.

\begin{definition}\label{def:maximal}
\begin{enumerate}
  \item An irreducible closed complex analytic subvariety $S\subsetneq\M$ is an \textbf{analytic WP locus} if $S_{\sm}$ is WP totally geodesic.
    It is \textbf{analytically maximal} if it is maximal by inclusion among such loci.
  \item An \textbf{algebraic WP locus} is an irreducible closed algebraic subvariety $Z\subseteq\M$ whose smooth locus is WP totally geodesic.
    It is \textbf{maximal} if it is proper and maximal by inclusion among proper algebraic WP loci.
\end{enumerate}
\end{definition}

\subsection{Main results}\label{sec:main}
Throughout the paper, we take $m:=\dim\M\ge2$.
\begin{thmmain}[Weak specialness]\label{thm:weak}
Let $S\subseteq\M$ be a WP totally geodesic complex submanifold.
Then $Y=\zar S$ is irreducible and weakly special, and $Y_{\sm}$ is WP totally geodesic.
\end{thmmain}

In particular, every algebraic WP locus $Z$ is weakly special.

\medskip

We will often assume that the derived group of $G_\M$ is the full connected group preserving the polarization.
That is,
\begin{equation*}\tag{MT}\label{eq:full} G_\M^{\der}=G_{\mathrm{pol}},\qquad G_{\mathrm{pol}}= \begin{cases}
  \Sp(V_\Q,Q) & \text{for odd }n,\\
  \SO(V_\Q,Q) & \text{for even }n .
\end{cases} \end{equation*}

\begin{thmmain}[Algebraicity]\label{thm:algebraicity}
Let $S\subsetneq\M$ be an analytic WP locus.
\begin{enumerate}
  \item If \eqref{eq:full} holds and $S$ is analytically maximal, then $S$ is algebraic.
  \item If $n=3$ and \eqref{eq:full} fails, then $S$ is algebraic without any maximality assumption.
\end{enumerate}
\end{thmmain}

Under the condition \eqref{eq:full}, we further apply the distribution theorem of Hodge loci of Baldi,
  Klingler and Ullmo \cite{BKU}, and we obtain the following non-density result.

\begin{thmmain}[Non-density]\label{thm:nondensity}
Assume \eqref{eq:full}.
There are finitely many proper closed Hodge special subvarieties $Y_1,\ldots,Y_k\subsetneq\M$
  such that every WP totally geodesic complex submanifold $S\subset\M$ with $\dim S<m$ satisfies
\[
  S\subseteq\bigcup_{i=1}^k Y_i\subsetneq\M .
\]
\end{thmmain}

\begin{remark}\label{rem:disks}
The assumption \eqref{eq:full} in Theorem~\ref{thm:nondensity} cannot be omitted.
Indeed, $\M$ may be locally Hermitian symmetric with respect to the WP metric,
  as in the case of Cynk--Hulek Calabi--Yau threefolds \cite{CynkHulek}, \cite[\S~2.1]{GarbagnatiGeemen}, \cite{LaterveerVial}.
In this case, a WP totally geodesic complex disk passes through every point of $\M$.
\end{remark}

Now we discuss boundedness and finiteness.
Fix a very ample line bundle $A$ on a projective compactification $\Mb$ of $\M$.
For a closed subvariety $Z\subset\M$, let $\deg_A Z$ denote the degree of its reduced closure in $\Mb$ with respect to $A$.

\begin{thmmain}[Boundedness]\label{thm:boundedness}
Assume \eqref{eq:full}.
There is a constant $D_A=D_A(\M,\Mb)$ such that $\deg_A Z\leq D_A$ for every maximal algebraic WP locus $Z\subset\M$.
\end{thmmain}

Theorem~\ref{thm:boundedness} leaves open the possibility that maximal algebraic WP loci move in positive-dimensional families.
We expect finiteness under \eqref{eq:full}.

\begin{conjmain}[Finiteness]\label{conj:finiteness}
If \eqref{eq:full} holds, then $\M$ contains only finitely many maximal algebraic WP loci.
\end{conjmain}

\noindent\textbf{Assumption.}
Let $(\Mb,\Delta)$ be a smooth projective compactification of $\M$ with simple normal crossings boundary $\Delta$,
  and let $(\overline E,\overline\theta)$ be the logarithmic Higgs bundle associated with the canonical extension.
For every maximal algebraic WP locus $Z\subsetneq\M$, we assume that the logarithmic Kodaira--Spencer map
  remains an isomorphism at every point of $\overline Z\cap\Delta$, where $\overline Z$ denotes the reduced closure of $Z$ in $\Mb$.
Equivalently, for every such $Z$, we require
\begin{equation*}\tag{KS}\label{eq:KS}
  \left.T_{\Mb}(-\log\Delta)\right|_{\overline Z} \xrightarrow[\ \sim\ ]{\ \overline\theta^{\,n,0}\ } \left.\big((\overline E^{n,0})^\vee\otimes\overline E^{n-1,1}\big)\right|_{\overline Z}.
\end{equation*}

On $\M$, the Kodaira--Spencer isomorphism ensures that the infinitesimal variation of the top Hodge line detects every nonzero tangent vector.
Since the source and target have the same rank, \eqref{eq:KS} amounts to requiring that the extended Higgs field
  detects every nonzero logarithmic tangent vector at each boundary point of $\overline Z$.

We prove Conjecture~\ref{conj:finiteness} under this assumption.

\begin{thmmain}\label{thm:finiteness}
Assume \eqref{eq:full}.
If there exists a compactification $(\Mb,\Delta)$ satisfying \eqref{eq:KS}, then $\M$ contains only finitely many maximal algebraic WP loci.
\end{thmmain}

\subsection{A Hodge-theoretic criterion for WP total geodesy}\label{sec:methods}

Let $F^\bullet$ be the Hodge filtration of the $\Z$PVHS $\V_\Z$ on $\M$ and $(E,\theta)$ its associated graded Higgs bundle.
Thus
\[
  E=\bigoplus_{p+q=n}E^{p,q},\qquad E^{p,q}=F^p/F^{p+1}, \qquad \theta^{p,q}\colon E^{p,q}\longrightarrow E^{p-1,q+1}\otimes\Omega^1_\M ,
\]
where $\theta=\oplus \theta^{p,q}$ is the Higgs field.
In particular, $E^{n,0}=F^n$ is a line bundle.

Let $V_\C$ be the trivial local system defined by $\V$ on the universal covering $\widetilde \M$. For a holomorphic map $B\to \M$, put
\begin{equation}\label{eq:span}
  W_B:=\Span_\C\{F^n_{\tilde b}\mid \tilde b\in\widetilde B\} \subset V_\C .
\end{equation}
So $W_B$ defines a complex local system $\W_B$ on $B$.
By definition, $\W_B$ is the smallest local subsystem of the pullback of $\V_\C$ whose associated flat bundle contains $F^n|_B$.

Suppose now that $B\subseteq\M$ is a smooth algebraic subvariety.
By Lemma~\ref{lem:orbit}, $\W_B$ underlies a $\C$PVHS.
Write $\W_B^{p,q}$ for its Hodge bundles.
Since $\W_B^{n,0}=E^{n,0}|_B$, the first Higgs map along $B$ factors through
\begin{equation}\label{eq:firstB}
  \theta_B^{n,0}\colon TB\longrightarrow (E^{n,0}|_B)^\vee\otimes\W_B^{n-1,1}.
\end{equation}
Local Torelli implies that this map is injective.
Thus we always have
\[
  \rk\W_B^{n-1,1}\geq\dim B .
\]

\begin{propmain}[Rank criterion]\label{prop:main}
Let $B\subseteq\M$ be a smooth algebraic subvariety.
Then
\begin{equation}\label{eq:intro}
  B\ \text{is WP totally geodesic} \quad\Longleftrightarrow\quad \rk\W_B^{n-1,1}=\dim B .
\end{equation}
Equivalently, $B$ is WP totally geodesic if and only if $\theta_B^{n,0}$ is an isomorphism.
\end{propmain}
Proposition~\ref{prop:main} gives a Hodge-theoretic characterization of WP totally geodesic subvarieties of Calabi--Yau moduli spaces.
This criterion is central to the proofs of all main results, Theorems~\ref{thm:weak}--\ref{thm:finiteness}.

The proof of Proposition~\ref{prop:main} in Section~\ref{sec:rank} combines Deligne's semisimplicity
  and fixed-part theorems with the Hodge-theoretic expression for the WP metric.

\subsection{Examples of WP totally geodesic subvarieties}\label{sec:examples-intro}

Chen, Hu, Sun and Zuo \cite[\S\S~4.2 and~5.4]{CHSZ} study non-rigid loci in moduli
  spaces via the bi-Hom scheme construction and the method of separation of variables.
We use these constructions to produce examples of WP totally geodesic subvarieties in moduli spaces of Calabi--Yau manifolds.

In Proposition~\ref{prop:biHom}, we show that the Zariski closure of the image of a bi-Hom scheme is WP totally geodesic under the unobstructedness conjecture.
See Section~\ref{sec:deform} for the definitions.

In Section~\ref{sec:examples}, we apply the method of separation of variables and Proposition~\ref{prop:main}
  to four families of Calabi--Yau threefolds, including the quintic family of Viehweg and Zuo \cite[Proposition~17]{VZ}.
The following table summarizes the local geometry and maximality of the resulting algebraic WP loci $Z\subset\M$.

\begin{center}
\small
\renewcommand{\arraystretch}{1.35}
\setlength{\tabcolsep}{5pt}
\begin{tabular*}{\linewidth}{@{\extracolsep{\fill}}ccccp{5.4cm}@{}}
  \hline
  Section & $\dim\M$ & $\dim Z$ & Local model of $Z$ & Maximality \\
  \hline
  \ref{sec:quintic} & $101$ & $14$ & $\mathbb B^{12}\times\mathbb B^2$ & Maximal. \\

  \ref{sec:sextic} & $103$ & $11$ & $\mathbb B^8\times\mathbb B^3$ & Contained in exactly two maximal WP loci of dimensions $35$ and $55$. \\

  \ref{sec:octic} & $86$ & $18$ & $D_{\mathrm{IV},17}\times\mathbb H$ & Contained in a $45$-dimensional WP locus. \\

  \ref{sec:opposite} & $6$ & $2$ & $\mathbb H\times\mathbb H$ & Contained in a maximal WP hypersurface of dimension $5$. \\
  \hline
\end{tabular*}
\end{center}

Here $\mathbb B^r$ denotes the complex unit ball of dimension $r$, $\mathbb H$ the upper half-plane,
  and $D_{\mathrm{IV},17}$ the $17$-dimensional irreducible type~IV domain of rank two.

In Section~\ref{sec:quintic}, we show that the Viehweg--Zuo family gives rise to a maximal algebraic WP locus
  which is \textbf{not maximal} among the proper special subvarieties of $\M$ in the sense of \cite[\S~4.4]{BKU}.
\subsection{Organization of the paper}

In Section~\ref{sec:rank}, we establish the Hodge-theoretic criterion for WP total geodesy (Proposition~\ref{prop:main}).
Section~\ref{sec:closure} is devoted to the proofs of Theorems~\ref{thm:weak}--\ref{thm:nondensity} on weak specialness,
  algebraicity and non-density by applying the Ax--Schanuel theorem of VHS \cite{BT}.

In Section~\ref{sec:degree}, we prove the boundedness Theorem~\ref{thm:boundedness}.
In Section~\ref{sec:finiteness}, we establish the unobstructedness of logarithmic maps
  under \eqref{eq:KS} and prove the conditional finiteness Theorem~\ref{thm:finiteness}.
Section~\ref{sec:examples} contains the four examples described in Section~\ref{sec:examples-intro}.

Appendix~\ref{sec:classification} describes the dichotomy for the period map and the generic Mumford--Tate group
  of moduli spaces of polarized Calabi--Yau threefolds, which is used in the proof of Theorem~\ref{thm:algebraicity}(ii).

\medskip
\subsection*{Acknowledgment}
After completing their paper \cite{HZ}, Hu and Zuo shared the manuscript with Shing-Tung Yau,
  who raised the question of finiteness of Weil--Petersson totally geodesic subvarieties in moduli spaces of Calabi--Yau manifolds.
We are grateful to him for his encouragement and for posing this interesting question.

\medskip
\subsection*{AI Declaration:}
The authors formulated the research questions and contributed several ideas to this paper including Proposition~\ref{prop:main}.
In discussions with the authors, ChatGPT suggested applying the Ax--Schanuel theorem and derived the key incidence estimate in Lemma~\ref{lem:incidence}.
It also assisted the authors with the proof of Proposition~\ref{prop:classification} and provided the key idea for proving the maximality statements in Proposition~\ref{prop:examples-maximal}.
AI tools were also used for polishing the writing.
All mathematical statements have been independently checked by the authors, who take full responsibility for the content.

\section{The top Hodge line and total geodesy}\label{sec:rank}

In this section, we shall prove Proposition~\ref{prop:main}.
We first recall the WP metric formula expressed by the curvature of the Hodge metric.
Lemma~\ref{lem:normal} establishes an orthogonality property of the first Higgs field along WP totally geodesic submanifolds.
As a consequence, Lemma~\ref{lem:germ} gives a local description of WP totally geodesic submanifolds in terms of the top Hodge line.

For algebraic $B\to\M$, Lemma~\ref{lem:orbit} shows that $\W_B$ defined in Section~\ref{sec:methods}
  is an irreducible $\C$PVHS and gives an explicit formula for $\W_B^{n-1,1}$.

\subsection{The WP metric and the Hodge metric}\label{sec:span}
Write $L=F^n$ for the top Hodge line in the holomorphic bundle $\mathcal V=\V_\C\otimes_\C\cO_\M$.
Let $\nabla$ denote the \textbf{Gauss--Manin connection} on $\mathcal V$.
We identify $E_x^{p,q}$ with $H_x^{p,q}$ smoothly via the Hodge decomposition.
Let $h$ be the Hodge metric induced by $Q$, with sign chosen so that $h$ is positive on $H^{n,0}$ and negative on $H^{n-1,1}$.

The $h$-orthogonal projection of $\nabla$ onto $L$ is the Chern connection $\nabla^L$ of $(L,h|_L)$.
For a local holomorphic frame $\Omega$ of $L$ and $v\in T_x\M$, we have
\begin{equation}\label{eq:Dv}
  \theta_v\Omega=(\nabla_v-\nabla^L_v)\Omega =\nabla_v\Omega- \frac{h(\nabla_v\Omega,\Omega)}{h(\Omega,\Omega)}\Omega .
\end{equation}
Thus $\theta^{n,0}$ is the second fundamental form of $L$ in $\mathcal V$.
By Griffiths transversality, $\theta_v\Omega$ lies in $H_x^{n-1,1}$ and represents $\theta^{n,0}(v)(\Omega_x)$.

By local Torelli and the curvature formula \cite{Tian,Todorov,Wang}, the first Higgs map
\begin{equation}\label{eq:LT}
  \theta^{n,0}\colon T_\M\iso L^\vee\otimes E^{n-1,1}, \qquad v\longmapsto(\Omega_x\mapsto \theta_v\Omega),
\end{equation}
is an isometry for the WP metric on the left and the Hodge metric on the right.
Explicitly,
\begin{equation}\label{eq:metric}
  g_{\WP}(v,\bar u) =-\partial_v\bar\partial_{\bar u}\log h(\Omega,\Omega) =-\frac{h(\theta_v\Omega,\theta_u\Omega)}{h(\Omega,\Omega)} .
\end{equation}

The span in \eqref{eq:span} can be computed on any nonempty open subset $O\subset\widetilde B$.
Indeed, a flat linear form vanishing on $L|_O$ vanishes on $L$ over $\widetilde B$.
Hence
\begin{equation}\label{eq:localspan}
  \Span_\C\{L_{\tilde b}\mid\tilde b\in O\}=W_B .
\end{equation}
In particular, passing to a finite \'etale cover does not change the span.

\begin{lemma}\label{lem:normal}
Let $S\subset\M$ be a WP totally geodesic complex submanifold of dimension $d$.
Put $W=W_S$ and let $N$ be the WP normal bundle of $S$.
Then for every $s\in S$,
\begin{equation}\label{eq:normal}
  \theta\Omega(N_s)\subset W^{\perp_h},\qquad W\cap H_s^{n-1,1}=\theta\Omega(T_sS).
\end{equation}
If $0<d<m:=\dim\M$, then $\codim_{V_\C}W>m-d$.
\end{lemma}

\begin{proof}
Since the WP metric is K\"ahler, the Chern connection on $T_\M$ agrees with the Levi--Civita connection on vectors of type $(1,0)$ \cite{Kobayashi}.
Therefore the orthogonal splitting $T_\M|_S=TS\oplus N$ is holomorphic and parallel along $S$.

Let $\nu$ be a local holomorphic section of $N$.
The coefficient of $\Omega$ in $\nabla^L_\nu\Omega$ is
\[
  f_\nu=\frac{h(\nabla_\nu\Omega,\Omega)}{h(\Omega,\Omega)} =\partial\log h(\Omega,\Omega)(\nu).
\]
For every $(1,0)$ tangent vector $u$ to $S$, by \eqref{eq:metric}, we have
\[
  \bar u(f_\nu)=-g_{\WP}(\nu,\bar u)=0.
\]
Hence $f_\nu$ is holomorphic on $S$, so that $\theta_\nu\Omega=\nabla_\nu\Omega-f_\nu\Omega$ is holomorphic even as a section of $\mathcal V|_S$.
By \eqref{eq:Dv}, $h(\theta_\nu\Omega(z),\Omega(z))=0$ for $z\in S$ near $s$.
Polarizing this identity in the independent variables $z$ and $\bar\zeta$, we have
\[
  h(\theta_\nu\Omega(z),\Omega(\zeta))=0
\]
for all $z,\zeta\in S$ near $s$.
By \eqref{eq:localspan}, $\theta\Omega(N_s)\subset W^{\perp_h}$.

Tangential differentiation preserves the constant subspace $W$.
Using \eqref{eq:LT} and \eqref{eq:metric}, we obtain
\[
  \theta\Omega(T_sS)\subseteq W\cap H_s^{n-1,1} \subseteq (\theta\Omega(N_s))^{\perp_h}\cap H_s^{n-1,1} =\theta\Omega(T_sS).
\]

Finally, \eqref{eq:normal} gives $\codim W\geq m-d$.
If equality holds, then $W^{\perp_h}=\theta\Omega(N_s)\subset H_s^{n-1,1}$ at every nearby $s\in S$.
Its complex conjugate $\overline{W^{\perp_h}}$ lies in $H_s^{1,n-1}$, and therefore $\overline{W^{\perp_h}}$ is orthogonal to every nearby top Hodge line.
By \eqref{eq:localspan}, $\overline{W^{\perp_h}}\subseteq W^{\perp_h}$.
For $n\geq3$ the two Hodge types are distinct.
This contradicts $\dim W^{\perp_h}=m-d>0$ when $0<d<m$.
\end{proof}

\begin{lemma}\label{lem:germ}
Let $S\subset\M$ be a WP totally geodesic complex submanifold.
Then for every $s\in S$,
\begin{equation}\label{eq:germ}
  \bigl(\{x\in\M\mid L_x\subset W_S\},s\bigr)_{\red}=(S,s).
\end{equation}
\end{lemma}

\begin{proof}
Put $d=\dim S$.
The differential of $x\mapsto\Omega(x)\bmod W_S$ at $s$ is
\[
  T_s\M\longrightarrow V_\C/W_S,\qquad v\longmapsto\theta_v\Omega\bmod W_S.
\]
By Lemma~\ref{lem:normal} and local Torelli, its kernel is $T_sS$.
Choose $m-d$ scalar components with independent differentials.
Their common zero germ is smooth of dimension $d$ and contains $(S,s)$, hence equals $(S,s)$.
\end{proof}

\subsection{The first step of the monodromy orbit}\label{sec:orbit}
Suppose now that $B$ is smooth, connected and quasi-projective, and that the map $B\to\M$ is algebraic.
We use the notation $G_B$, $H_B$ and $\gh_B$ of Section~\ref{sec:background}.

At each $b\in B$, the weight-zero Hodge structure on $\End(V_\C)$ induces a Hodge decomposition
\[
  \gh_B=\bigoplus_{j\in\Z}\gh_B^{j,-j},\qquad\gh_B^{j,-j}=\{X\in\gh_B\mid XH_b^{p,q}\subseteq H_b^{p+j,q-j}\text{ for all }p,q\},
\]
since $H_B\triangleleft G_B^{\der}$ \cite[(3.11)]{Schmid}, \cite[\S\S~4.5--4.6]{BKU}.

\begin{lemma}\label{lem:orbit}
The local system $\W_B$ underlies a $\C$PVHS and is irreducible under $H_{B,\C}$.
At each $b\in B$ and for $0\ne\Omega\in L_b$ one has
\begin{equation}\label{eq:orbit}
  (\W_B^{n-1,1})_b=\gh_B^{-1,1}\Omega .
\end{equation}
\end{lemma}

\begin{proof}
Pass to a finite \'etale cover so that the algebraic monodromy group is connected.
By Deligne's semisimplicity and fixed-part theorems \cite[Corollary~4.1.2 and \S~4.2]{Deligne},
\[
  \V_\C|_B=\bigoplus_{\lambda\in I}\mathbb U_\lambda\otimes M_\lambda ,
\]
where the $\mathbb U_\lambda$ are pairwise nonisomorphic irreducible $\C$PVHS,
  and the multiplicity spaces $M_\lambda$ carry constant Hodge structures \cite[before Proposition~14]{VZ}.

Since $L$ has rank one, exactly one summand $\mathbb U_{\lambda_0}\otimes M_{\lambda_0}$ contributes to $L$.
Writing $\mathrm{top}$ for the highest Hodge decomposition component, we have
\[
  L|_B=U_{\lambda_0}^{\mathrm{top}} \otimes M_{\lambda_0}^{\mathrm{top}},
\]
where both factors have rank one.
Since $M_{\lambda_0}^{\mathrm{top}}$ is constant, irreducibility gives
\[
  \W_B=\mathbb U_{\lambda_0}\otimes M_{\lambda_0}^{\mathrm{top}}.
\]
The restriction of $h$ is nondegenerate by the Hodge--Riemann relations.
Thus $\W_B$ underlies a $\C$PVHS.

Set $\gh_{B,<0}=\bigoplus_{j<0}\gh_B^{j,-j}$.
The positive-degree terms annihilate $\Omega$, and $\gh_B^{0,0}\Omega\subseteq\C\Omega$.
Irreducibility and the Poincar\'e--Birkhoff--Witt theorem \cite{Humphreys} therefore give
\[
  W_B=\mathcal U(\gh_B)\Omega=\mathcal U(\gh_{B,<0})\Omega ,
\]
where $\mathcal U$ denotes the universal enveloping algebra.
A product of operators of strictly negative degree has degree $-1$ only if it consists of a single operator of degree $-1$.
Taking the $(n-1,1)$-part gives \eqref{eq:orbit}.
\end{proof}

\begin{proof}[Proof of Proposition~\ref{prop:main}]
By \eqref{eq:firstB}, it suffices to prove that $B$ is WP totally geodesic if and only if $\theta_B^{n,0}$ is surjective.
Suppose first that $B$ is WP totally geodesic.
Fix $b\in B$ and $0\ne\Omega\in L_b$.
In a flat frame, Lemma~\ref{lem:orbit} and \eqref{eq:normal} give
\[
  (\W_B^{n-1,1})_b=W_B\cap H_b^{n-1,1}=\theta\Omega(T_bB) .
\]
Hence $\theta_B^{n,0}$ is surjective.

Conversely, if $\theta_B^{n,0}$ is surjective, it is an isomorphism.
The polarized splitting $\V_\C|_B=\W_B\oplus\W_B^{\perp_h}$ induces via \eqref{eq:LT} a holomorphic orthogonal splitting
\[
  T_\M|_B\simeq \underbrace{(L^\vee|_B\otimes\W_B^{n-1,1})}_{TB} \ \oplus\ \bigl(L^\vee|_B\otimes(\W_B^{\perp_h})^{n-1,1}\bigr).
\]
The Chern connection of the WP metric therefore preserves $TB$.
Since the metric is K\"ahler, the second fundamental form of $B$ vanishes.
\end{proof}

\section{Ax--Schanuel and WP total geodesy}\label{sec:closure}

In this section we prove Theorems~\ref{thm:weak}--\ref{thm:nondensity}.
We first use the Ax--Schanuel theorem \cite{BT} to establish an incidence estimate in Lemma~\ref{lem:incidence}.
For a WP totally geodesic complex submanifold $S\subsetneq\M$,
  we prove the weak specialness Theorem~\ref{thm:weak} by combining this estimate with the criterion in Proposition~\ref{prop:main}.

Under \eqref{eq:full}, for a WP locus $S$, Proposition~\ref{prop:proper} shows that $\zar S\subsetneq\M$ whenever $\dim S<\dim\M$.
We use this to prove Theorem~\ref{thm:nondensity} and Theorem~\ref{thm:algebraicity}\textup{(i)}.
Finally, we treat the Hermitian case using the description of the period map
  in Appendix~\ref{sec:classification} and complete the proof of Theorem~\ref{thm:algebraicity}(ii).

\subsection{An incidence estimate}

Let $B\subseteq\M$ be a smooth irreducible algebraic subvariety.
Fix $b\in B$ and a Hodge flag $F_b^\bullet$.
Let $D_B=H_B(\R)^+\cdot F_b^\bullet$ be the monodromy domain of $B$, with compact dual $\Db_B=H_B(\C)\cdot F_b^\bullet$.

For a subspace $W\subset V_\C$ containing $L_b$, define $I_W:=\{F^\bullet\in\Db_B\mid F^n\subset W\}.$
We define the local codimension of $I_W$ at $F_b^\bullet$ by
\[
  \codim_{F_b^\bullet}(I_W,\Db_B) :=\dim\Db_B-\dim_{F_b^\bullet}I_W.
\]
\begin{lemma}\label{lem:incidence}
Let $B^\circ\subseteq B$ be a Zariski dense connected complex submanifold and let $q_B:=\rk\W_B^{n-1,1}$.
For $b\in B^\circ$, suppose that a local period lift $\widetilde\Phi$ satisfies $\widetilde\Phi(B^\circ,b)\subseteq I_W$.
Then
\begin{align}
  q_B-\dim\bigl(W\cap(W_B)^{n-1,1}_b\bigr) &\leq \codim_{F_b^\bullet}(I_W,\Db_B) \label{eq:incidence}\\
  &\leq \dim B-\dim B^\circ. \label{eq:upper}
\end{align}
\end{lemma}

\begin{proof}
Let $\cG_{B^\circ}$ be the graph germ of $\widetilde\Phi$ restricted to $B^\circ$ at $b$.
By the Ax--Schanuel theorem \cite[Theorem~1.1]{BT}, \cite[Theorem~4.16]{BKU},
\[
  \dim\zar{\cG_{B^\circ}} \geq\dim B^\circ+\dim\Db_B.
\]
Indeed, otherwise the projection of the graph germ would lie in a proper weakly special subvariety of $B$,
  contradicting the Zariski density of $B^\circ$ by analytic continuation.
Since $\cG_{B^\circ}\subseteq B\times I_W$, we obtain
\[
  \dim B^\circ+\dim\Db_B \leq\dim\zar{\cG_{B^\circ}} \leq\dim B+\dim_{F_b^\bullet}I_W,
\]
which proves \eqref{eq:upper}.

For the lower bound, the differential of the defining condition $F^n\subset W$ at $F_b^\bullet$, restricted to the degree $-1$ directions, is
\[
  \gh_B^{-1,1}\longrightarrow\Hom(L_b,V_\C/W), \qquad X\longmapsto(\Omega\mapsto X\Omega\bmod W).
\]
By Lemma~\ref{lem:orbit}, for $0\ne\Omega\in L_b$ we have
\[
  \gh_B^{-1,1}\Omega=(W_B)^{n-1,1}_b.
\]
Hence the rank of this differential is $q_B-\dim\bigl(W\cap(W_B)^{n-1,1}_b\bigr)$, proving \eqref{eq:incidence}.
\end{proof}

\subsection{Weak specialness}

\begin{proof}[Proof of Theorem~\ref{thm:weak}]
The identity theorem \cite{Chirka} gives irreducibility of $Y$.

\smallskip\noindent
\emph{Step~1. Total geodesy.}
Put $B:=Y_{\sm}$ and $B^\circ:=S\cap B$.
The complement of $B^\circ$ in $S$ is a proper analytic subset.
Thus $B^\circ$ is connected and Zariski dense in $B$.
In a common flat chart at $b\in B^\circ$, take $W=W_S$.
By \eqref{eq:localspan} and \eqref{eq:normal},
\[
  W\subset W_B,\qquad W\cap(W_B)^{n-1,1}_b=\theta\Omega(T_bS) .
\]
Let $d=\dim S$.
Since $\widetilde\Phi(B^\circ,b)\subseteq I_W$ and $\dim\theta\Omega(T_bS)=d$ by local Torelli, Lemma~\ref{lem:incidence} gives
\[
  q_B-d\leq\codim_{F_b^\bullet}(I_W,\Db_B) \leq\dim Y-d.
\]
Thus $q_B\leq\dim Y$ and $Y_{\sm}$ is WP totally geodesic by Proposition~\ref{prop:main}.

\smallskip\noindent
\emph{Step~2. Weak specialness.}
By \cite[Lemma~4.8]{BKU}, it suffices to show that $Y$ is maximal among irreducible closed algebraic subvarieties with the same algebraic monodromy group.

Let $C\supseteq Y$ be such a subvariety and take a resolution $\pi\colon\widehat C\to C$.
Choose a smooth locally closed subvariety of $\pi^{-1}(B)$ dominating $B$.
Since dominant pullback preserves algebraic monodromy, we have $H_{\widehat C}=H_B$.

At a point above $b\in B$, take $0\ne\Omega\in L_b$.
By local Torelli, Lemma~\ref{lem:orbit} and Step~1,
\[
  \dim C \leq\rk\W_{\widehat C}^{n-1,1} =\dim(\gh_{\widehat C}^{-1,1}\Omega) =\dim(\gh_B^{-1,1}\Omega) =\dim Y.
\]
Hence $C=Y$, proving that $Y$ is weakly special.
\end{proof}

\subsection{Monodromy and non-density}

Under \eqref{eq:full}, we have
\begin{equation}\label{eq:fullmon}
  H_\M=G_\M^{\der}=G_{\mathrm{pol}}.
\end{equation}
Indeed, $H_\M$ is a normal subgroup of $G_\M^{\der}$ by \cite[\S~5]{Andre}, and is nontrivial by the fixed-part theorem and local Torelli.
The assertion follows from the almost simplicity of $G_{\mathrm{pol}}$, since $r:=\rk\V_\Z\geq 2+2m\geq6$.

\begin{proposition}\label{prop:proper}
Let $S\subset\M$ be a connected WP totally geodesic complex submanifold with $d=\dim S<m$, and put $Y=\zar S$.
Then $H_Y\ne G_{\mathrm{pol}}$ and $G_Y^{\der}\ne G_{\mathrm{pol}}$.
In particular, under \eqref{eq:full}, we have $Y\subsetneq\M$.
\end{proposition}

\begin{proof}
Suppose $H_Y=G_{\mathrm{pol}}$.
Put $B=Y_{\sm}$, $W=W_S$ and $k=\codim_{V_\C}W$.
As in the proof of Theorem~\ref{thm:weak}, apply \eqref{eq:upper} to $B^\circ=S\cap B$ at $b\in B^\circ$.
Together with Lemma~\ref{lem:normal}, this gives
\begin{equation}\label{eq:contr}
  k>m-d,\qquad \codim_{F_b^\bullet}(I_W,\Db_B)\leq\dim Y-d\leq m-d.
\end{equation}
The top-line projection is a smooth surjection of homogeneous spaces
\[ \Db_B\longrightarrow \begin{cases}
  \PP(V_\C) & (n\text{ odd}),\\
  \mathcal Q=\{[v]\in\PP(V_\C)\mid Q(v,v)=0\} & (n\text{ even}).
\end{cases} \]
In odd weight the inverse image of $\PP(W)$ has codimension $k$.
In even weight we have
\[ \codim_{\mathcal Q}(\mathcal Q\cap\PP(W)) =\begin{cases}
  k & Q|_W\ne0,\\
  k-1 & Q|_W=0.
\end{cases} \]
Only the last case could satisfy \eqref{eq:contr}.
Then $W$ is totally isotropic with respect to $Q$, and $r\geq2+2m$ implies
\[
  k-1\geq r/2-1\geq m>m-d.
\]
This is again impossible.
The same argument as in \eqref{eq:fullmon}, applied to $Y_{\sm}$, shows that $G_Y^{\der}\ne G_{\mathrm{pol}}$.
\end{proof}

\begin{proof}[Proof of Theorem~\ref{thm:nondensity}]
Consider a WP totally geodesic complex submanifold $S\subset\M$ with $\dim S<m$.
Put $Y=\zar S$.
By Proposition~\ref{prop:proper} and \eqref{eq:full},
\[
  G_Y^{\der}\subsetneq G_\M^{\der}.
\]
The Hodge special closure of $Y$ is therefore proper by \cite[Theorem~1.1 and Lemma~4.7]{BKU}.
It has positive period dimension by local Torelli.
Consequently
\[
  S\subset Y\subset\Sigma:=\HL(\M,\V^\otimes)_{\mathrm{pos}},
\]
where $\Sigma$ is the union of strict special subvarieties of positive period dimension.

By \eqref{eq:fullmon}, $H_\M=G_\M^{\der}=G_{\mathrm{pol}}$, and $G_\M^{\mathrm{ad}}$ is simple.
Since $n\geq3$, $h^{n,0}=1$ and $h^{n-1,1}=m>0$, \cite[Corollary~3.3]{Khelifa} implies
  that $\V_\Z$ has level at least three in the sense of \cite[Definitions~4.13 and~4.15]{BKU}.
Thus, by \cite[Theorem~1.5]{BKU}, $\Sigma$ is a finite union of proper closed Hodge special subvarieties.
\end{proof}

\subsection{Algebraicity}

\begin{proof}[Proof of Theorem~\ref{thm:algebraicity}\textup{(i)}]
Since $S$ is irreducible, $S_{\sm}$ is connected and dense in $S$.
By Theorem~\ref{thm:weak}, $Y=\zar{S_{\sm}}$ is an algebraic WP locus containing $S$.
Since $0<\dim S<m$, Proposition~\ref{prop:proper} and \eqref{eq:full} give $Y\subsetneq\M$.
Analytic maximality now gives $S=Y$.
\end{proof}

To complete the proof of Theorem~\ref{thm:algebraicity}, we use the description of the period map for moduli spaces
  of polarized Calabi--Yau threefolds given in Proposition~\ref{prop:classification} of Appendix~\ref{sec:classification}.
We first recall Moonen's characterization of weak specialness and generalize it in Proposition~\ref{prop:Hermitian}.

Let $(G,D_G)$ be a connected Shimura datum and let
\[
  X=X_G=\Gamma_G\backslash D_G
\]
be the connected Shimura variety of Definition~\ref{def:data}, with $\Gamma_G$ neat.
Let $g_X$ be the metric on $X$ induced by an invariant K\"ahler metric on $D_G$.
Recall that $X$ carries a $\Z$PVHS $\V_{X,\Z}$ of weight zero associated with the adjoint
  representation of $G^{\mathrm{ad}}$ \cite[\S~11.1]{BKU}, \cite[Proposition~5.9]{MilneSV}.

By Moonen's characterization \cite[Theorem~4.3]{Moonen}, an irreducible closed algebraic subvariety
  of $X$ is weakly special if and only if its smooth locus is totally geodesic with respect to $g_X$.

Consider an \'etale morphism
\begin{equation}\label{eq:p}
  p\colon B\longrightarrow X
\end{equation}
with $B$ quasi-projective.
We equip $B$ with the pullback $\Z$PVHS $\V_{B,\Z}:=p^*\V_{X,\Z}$.
The following proposition extends Moonen's characterization to $B$ without assuming that $p$ is proper.

\begin{proposition}\label{prop:Hermitian}
Let $p\colon B\to X$ be as in \eqref{eq:p} and let $S\subseteq B$ be an irreducible closed complex analytic subvariety.
Then $S_{\sm}$ is totally geodesic with respect to $p^*g_X$ if and only if $S$ is algebraic and weakly special.
\end{proposition}

\begin{proof}
Suppose first that $S$ is algebraic and weakly special.
Then $S$ is an irreducible component of $p^{-1}(Z)$ for some weakly special subvariety $Z\subset X$.
By \cite[Theorem~4.3]{Moonen}, $Z_{\sm}$ is totally geodesic.
Since $p$ is \'etale and locally isometric, $S_{\sm}$ is totally geodesic on the dense
  open subset $S_{\sm}\cap p^{-1}(Z_{\sm})$ and hence everywhere totally geodesic.

Conversely, suppose that $S_{\sm}$ is totally geodesic.
Put $D=D_G$ and let $\pi\colon D\to X$ be the uniformization.
Write $\Gamma$ for the image of $\Gamma_G$ in $G^{\mathrm{ad}}(\Q)$.
Put $d=\dim_\C S$ and $Z:=\zar{p(S)}$.

Since $p$ is quasi-finite, the base change $p^{-1}(Z)\to Z$ is finite over a dense open $Z^0\subset Z_{\sm}$ \cite[Tag~03I1]{Stacks}.
Since $S$ is closed, Remmert's proper mapping theorem \cite[Ch.~V, \S~C]{GunningRossi} shows that $S_X^\circ:=p(S)\cap Z^0$ is closed analytic in $Z^0$.
It also has pure dimension $d$.

Choose $s\in S_{\sm}$ with $p(s)\in (S_X^\circ)_{\sm}$ and a local lift $\widetilde p\colon U\to D$
  of $p|_U$ on a sufficiently small neighborhood $U$ of $s$ in $S_{\sm}$.
The germ of $\widetilde p(U)$ at $\widetilde p(s)$ extends to a totally geodesic complex subdomain $D'\subset D$ by \cite[Proposition~2.4]{MokRetraction}.
Since $S$ is irreducible and $D'$ is connected, analytic continuation gives $Z=\zar{p(U)}=\zar{\pi(D')}$.

Now $D'_0:=D'\cap\pi^{-1}(Z^0)$ is connected, being the complement of a proper analytic subset of $D'$.
Since $D'_0\cap\pi^{-1}(S_X^\circ)$ contains a neighborhood of $\widetilde p(s)$ in $D'$, it equals $D'_0$.
Hence
\[
  \overline{\pi(D')}^{\,\mathrm{top}}\cap Z^0 \subseteq S_X^\circ.
\]

By Ratner's orbit-closure theorem in the form of \cite[Proposition~2.3, Theorems~4.4 and~5.3]{UllmoYafaevFlows},
  there exists a closed connected Lie subgroup $H\subset G^{\mathrm{ad}}(\R)^+$ such that $\Gamma\cap H$ is a lattice in $H$ and
\[
  D'\subset H\cdot \widetilde p(s),\qquad \overline{\pi(D')}^{\,\mathrm{top}}=\pi(H\cdot \widetilde p(s)).
\]
Since $\pi(\widetilde p(s))\in (S_X^\circ)_{\sm}$ and $\pi$ is locally biholomorphic, it follows that
\[
  2d\leq\dim_\R(H\cdot \widetilde p(s)) \leq\dim_\R S_X^\circ=2d.
\]
Thus $D'$ is open and closed in the connected orbit $H\cdot \widetilde p(s)$, whence $D'=H\cdot \widetilde p(s)$.

Since the stabilizer of $\widetilde p(s)$ in $H$ is compact, the quotient
\[
  Y:=(\Gamma\cap H)\backslash D'
\]
has finite Bergman volume.
As $D'$ is a bounded symmetric domain, $Y$ is quasi-projective by \cite[Corollary~2]{Yeung}.
By Borel's algebraicity theorem \cite[Theorem~3.10]{BorelExtension}, the natural map $Y\to X$ is algebraic.
Consequently,
\[
  d\leq\dim Z=\dim\zar{\pi(D')}\leq\dim Y=d.
\]

Since $p$ is \'etale, $p^{-1}(Z)$ is pure of dimension $d=\dim S$.
Hence $S$, being a closed irreducible analytic subset of the same dimension, is an irreducible component of $p^{-1}(Z)$.
Moreover, $Z=\zar{\pi(D')}$ is weakly special by \cite[Theorem~5.3 and Proposition~2.6]{UllmoYafaevFlows}.
Thus $S$ is algebraic and weakly special by definition.
\end{proof}

\begin{proof}[Proof of Theorem~\ref{thm:algebraicity}\textup{(ii)}]
Suppose that $n=3$ and \eqref{eq:full} fails.
Since $H_\M\subseteq G_\M^{\der}\subsetneq\Sp(V_\Q,Q)$, we are in case~\textup{(ii)} of Proposition~\ref{prop:classification}.
By Step~3 of its proof, there exist a finite \'etale cover $r\colon\M'\to\M$ and an \'etale morphism
\[
  p\colon\M'\longrightarrow X_G
\]
with $G=H_\M^{\mathrm{ad}}$ such that $r^*g_{\WP}=p^*g_{X_G}$.

Let $S'$ be an irreducible component of $r^{-1}(S)$.
Since $r$ is finite \'etale, $r(S')$ is a closed analytic subset of $S$ of dimension $\dim S$.
Hence $r(S')=S$ by irreducibility.
Since $r$ is a local isometry, $S'_{\sm}$ is totally geodesic for $p^*g_{X_G}$.
Proposition~\ref{prop:Hermitian} gives the algebraicity of $S'$.
Thus $S$ is also algebraic by the finiteness of $r$.
\end{proof}

\section{Boundedness of the degrees}\label{sec:degree}
In this section we prove Theorem~\ref{thm:boundedness}.
We first establish the following relative boundedness result using a version
  of the Ax--Schanuel theorem for families due to Baldi and Urbanik \cite[Proposition~8.1]{BU}.

\begin{proposition}\label{prop:relative}
For every fixed proper closed algebraic subset $E\subsetneq\M$, the degrees of the maximal algebraic WP loci of $\M$ contained in $E$ are uniformly bounded.
\end{proposition}

\begin{proof}
Suppose that there exist maximal algebraic WP loci of unbounded degree.
Choose an irreducible closed $Y\subseteq E$ of least dimension containing maximal algebraic WP loci of unbounded degree.
Put $B=Y_{\sm}$.

\smallskip\noindent
\emph{Step 1. The incidence family.}
After passing to a finite \'etale cover of $B$, still denoted by $B$, we may assume that the monodromy is Zariski dense in $H_B$.
Let $P\to B$ be the flat $H_{B,\C}$-torsor of monodromy frames \cite[\S~4.6]{BU}.
Write $L(p)$ for the top Hodge line in the frame $p$ and $\cL_p$ for the horizontal leaf through $p$.

Let $Z\subset Y$ be a maximal algebraic WP locus meeting $Y_{\sm}$.
Choose a frame $p$ over a lift of a general point $z\in Z_{\sm}\cap Y_{\sm}$.
In this frame consider the subspace $W_{Z_{\sm}}\subset V_\C$ defined in \eqref{eq:span}, and put
\[
  a=\dim W_{Z_{\sm}},\qquad d=\dim Z.
\]

For each $W\in\Gr(a,V_\C)$, define $P_W:=\{q\in P\mid L(q)\subset W\}.$
By \eqref{eq:germ}, the projection to the base identifies the germ of $\cL_p\cap P_{W_{Z_{\sm}}}$ at $p$ with $(Z,z)$.
In particular,
\[
  \dim_p(\cL_p\cap P_{W_{Z_{\sm}}})=d.
\]

For each of the finitely many possible pairs $(a,d)$, consider the incidence locus
\[
  \mathcal Z_{a,d} =\{(p',W)\in P\times\Gr(a,V_\C)\mid p'\in P_W,\ \dim_{p'}(\cL_{p'}\cap P_W)\geq d\}.
\]
Thus $(p,W_{Z_{\sm}})\in\mathcal Z_{a,d}$.
By Chevalley's theorem, the set
\[
  \{W\in\Gr(a,V_\C)\mid P_W\ne\varnothing\}
\]
is constructible.
Decompose it into finitely many locally closed subvarieties.
Over each stratum, the $P_W$ form an algebraic family in the sense of \cite[Definition~1.9]{BU}.
Hence $\mathcal Z_{a,d}$ is constructible by \cite[Proposition~3.10]{BU}.
In local flat coordinates, upper semicontinuity of fibre dimension implies that $\mathcal Z_{a,d}$ is analytically closed, hence Zariski closed on each stratum.

On each stratum above, write the irreducible decomposition
\[
  \mathcal Z_{a,d} =\bigcup_{i=1}^{r_{a,d}}(\mathcal Z_{a,d})_i.
\]
We claim that for some fixed $(a,d)$ and $i$, the natural projection
\[
  R:=(\mathcal Z_{a,d})_i\longrightarrow B
\]
is dominant, and that there exists a sequence of maximal algebraic WP loci $Z_j\subset Y$ with $\deg_A Z_j\to\infty$ such that
\[
  (p_j,W_{(Z_j)_{\sm}})\in R
\]
for suitable frames $p_j$ over lifts of general points $z_j\in (Z_j)_{\sm}\cap Y_{\sm}$.

Indeed, the closures in $Y$ of the images of all nondominant components,
  together with $Y_{\mathrm{sing}}:=Y\setminus Y_{\sm}$, form a proper closed subset $Y'$ of $Y$.
By minimality of $Y$, the maximal algebraic WP loci contained in $Y'$ have bounded degree.
For each $Z\nsubseteq Y'$, choose $z\in Z\setminus Y'$ and therefore $(p,W_{Z_{\sm}})$ lies in a component dominating $B$.
The claim follows from the finiteness of the pairs $(a,d)$ and of the irreducible components.

\smallskip\noindent
\emph{Step 2. A uniform consequence of Ax--Schanuel.}
Apply \cite[Proposition~8.1]{BU} to the dominant component $R$ obtained in Step~1.
There exists a normal algebraic subgroup $N\triangleleft H_B$ such that, for each $j$, there are a weakly special
  subvariety $C_j\subseteq B$ with $H_{C_j}\subseteq N$ and an $N_\C$-subtorsor $P_{C_j}$ over $C_j$ containing the germ of
\[
  \cL_{p_j}\cap P_{W_{(Z_j)_{\sm}}}
\]
at $p_j$.
Moreover, all the $C_j$ belong to a common algebraic family.

By \cite[(8.1)]{BU}, we have
\begin{align}\label{eq:codim}
  \codim_{p_j} \bigl(P_{C_j}\cap P_{W_{(Z_j)_{\sm}}},P_{C_j}\bigr) \leq \dim_{p_j}(\cL_{p_j}\cap P_{C_j})-d\leq \dim C_j-d,
\end{align}
where the last inequality follows since $\cL_{p_j}$ projects locally isomorphically to $B$.

Put $\gn=\Lie(N_\C)$.
Since $N\triangleleft H_B$, $\gn$ is preserved by the Hodge cocharacter.
Let $\Omega$ denote a local generator of the top Hodge line.
As in the proof of \eqref{eq:incidence}, the differential of the incidence condition in the fibre directions of $P_{C_j}$ at $p_j$ is given, up to sign, by
\[
  \gn\longrightarrow V_\C/W_{(Z_j)_{\sm}},\qquad X\longmapsto X\Omega\bmod W_{(Z_j)_{\sm}}.
\]
Since $\gn^{-1,1}\Omega\subset H_{z_j}^{n-1,1}$, the rank of the above differential map is at least $\dim(\gn^{-1,1}\Omega)-d$ by \eqref{eq:normal}.
By the implicit function theorem on the fibre, we obtain
\[
  \dim_{p_j}(P_{C_j}\cap P_{W_{(Z_j)_{\sm}}}) \leq \dim C_j+\dim N-\dim(\gn^{-1,1}\Omega)+d.
\]
Thus \eqref{eq:codim} gives
\[
  \dim(\gn^{-1,1}\Omega)-d \leq \codim_{p_j} \bigl(P_{C_j}\cap P_{W_{(Z_j)_{\sm}}},P_{C_j}\bigr) \leq \dim C_j-d.
\]

Since $N\triangleleft H_B$, the dimension of $\gn^{-1,1}\Omega$ is constant on the monodromy domain $D_B$.
Hence, at a general smooth point of $C_j$, local Torelli, Lemma~\ref{lem:orbit} and $H_{C_j}\subseteq N$ give
\[
  \dim C_j \leq\rk\W_{(C_j)_{\sm}}^{n-1,1} =\dim(\gh_{C_j}^{-1,1}\Omega) \leq\dim(\gn^{-1,1}\Omega) \leq\dim C_j.
\]

By abuse of notation, write $C_j$ also for the reduced closure of its image in $\M$.
By \eqref{eq:localspan} and Proposition~\ref{prop:main}, it is an algebraic WP locus.
It contains the germ $(Z_j,z_j)$ and hence all of $Z_j$.
Maximality forces $Z_j=C_j$.

\smallskip\noindent
\emph{Step 3. Bounding the degrees.}
Since the $C_j$ in Step~2 belong to a common algebraic family, their images in $\M$ form a constructible family by Chevalley's theorem.
Hence their Zariski closures in $\Mb$ have uniformly bounded degrees \cite[proof of Lemma~18]{BD}.
By Step~1, this contradicts $\deg_A Z_j\to\infty$.
\end{proof}

\begin{proof}[Proof of Theorem~\ref{thm:boundedness}]
This follows directly from Theorem~\ref{thm:nondensity} and Proposition~\ref{prop:relative}.
\end{proof}

\section{Conditional finiteness}\label{sec:finiteness}

In this section we prove Theorem~\ref{thm:finiteness}.
Under \eqref{eq:KS}, we first establish the unobstructedness Proposition~\ref{prop:smooth} of logarithmic
  maps associated with maximal algebraic WP loci in the framework of Chen, Hu, Sun and Zuo \cite{CHSZ}.
We also prove that every unobstructed bi-Hom scheme produces a WP totally geodesic subvariety of $\M$ in Proposition~\ref{prop:biHom}.

If there were infinitely many maximal algebraic WP loci, the boundedness Theorem~\ref{thm:boundedness} would give a positive-dimensional family.
Using unobstructedness, we produce a non-rigid morphism into $\M$ in the sense of \cite[Definition~3.1.1]{CHSZ}.
Using the Hodge-theoretic criterion of Proposition~\ref{prop:main},
  we produce a strictly larger proper algebraic WP locus, contradicting maximality (Proposition~\ref{prop:conditional}).

\subsection{Unobstructedness of logarithmic maps}\label{sec:deform}

Let $Z$ be a maximal algebraic WP locus and choose a smooth projective model
\[
  i\colon X\to\overline Z\subset\Mb
\]
with $D=(i^{-1}\Delta)_{\red}$ a simple normal crossing divisor.
Put $U=X\setminus D$ and write $\Delta=\sum_\alpha\Delta_\alpha$.
Since the level is $N\geq3$, the local monodromies around $\Delta$ are unipotent by the monodromy
  theorem \cite[Lemma~(4.5)]{Schmid} and the neatness of the principal congruence subgroup.

Let $(E_X,\theta_X)$ be the logarithmic Higgs bundle associated with $(i|_U)^*\V$.
Since the local monodromies are unipotent, the canonical extension and the extended Hodge filtration commute
  with pullback \cite[Ch.~II, Proposition~5.2]{DeligneReg}, \cite[Theorem~(4.12)]{Schmid}.
Thus \eqref{eq:KS} gives
\begin{equation}\label{eq:b}
  b\colon\cF=i^*T_{\Mb}(-\log\Delta) \iso \cG=(E_X^{n,0})^\vee\otimes E_X^{n-1,1}.
\end{equation}

Following \cite[\S\S3.5 and 4.2]{CHSZ}, we define the log Hom scheme
\begin{equation}\label{eq:Hom}
  \cH_i:=\left\{ f\colon (X,D)\to(\Mb,\Delta) \ \middle|\ f^*\Delta_\alpha=i^*\Delta_\alpha \text{ for all }\alpha \right\}.
\end{equation}
It is a locally closed subscheme of $\Hom(X,\Mb)$ by the same Hilbert scheme construction as in \cite[proof of Theorem~4.2.8]{CHSZ}.

\begin{proposition}\label{prop:smooth}
The scheme $\cH_i$ is smooth at $[i]$, of dimension
\begin{equation}\label{eq:N}
  \dim_{[i]}\cH_i=h^0(X,\cF)=h^0(X,\cG).
\end{equation}
\end{proposition}

\begin{proof}
We adapt the Higgs bundle argument of Viehweg and Zuo \cite[proof of Proposition~10 and Corollary~13]{VZ}, keeping the multiplicities in \eqref{eq:Hom} fixed.
Put $A_k=\C[t]/(t^{k+1})$, $X_k=X\times\Spec A_k$ and $D_k=D\times\Spec A_k$.
For $f_k\in\cH_i(A_k)$ reducing to $i$, let $T^1(f_k)$ denote its lifts over $A_k[\epsilon]/(\epsilon^2)$.

Choose local coordinates $x_j$ on $X$ and $y_\alpha$ on $\Mb$ adapted to the boundary divisors $D$ and $\Delta$, respectively.
For each local boundary component $\Delta_\alpha=\{y_\alpha=0\}$, write
\[
  f_k^*y_\alpha=u_{\alpha,k}\prod_j x_j^{m_{\alpha j}},
\]
where $u_{\alpha,k}$ is a unit and $m_{\alpha j}$ is the multiplicity of $D_j=\{x_j=0\}$ in $i^*\Delta_\alpha$.
A lift $\widetilde f_k$ preserves the prescribed divisors if and only if
\[
  \widetilde f_k^*y_\alpha =(1+\epsilon v_\alpha)f_k^*y_\alpha
\]
for some local functions $v_\alpha$ on $X_k$.
These are unique since $f_k^*y_\alpha$ is a nonzerodivisor, while the remaining coordinates vary freely.
Thus
\begin{equation}\label{eq:tangent}
  T^1(f_k)=H^0(X_k,f_k^*T_{\Mb}(-\log\Delta)),\qquad T_{[i]}\cH_i=H^0(X,\cF).
\end{equation}

\smallskip\noindent
\emph{Step~1. Lifting Higgs endomorphisms.}
Let $(\mathcal V_k,F^\bullet,\nabla_k)$ be the filtered logarithmic pullback along $f_k$ relative to $A_k$, with Higgs bundle $(E_k,\theta_k)$.
Consider the relative logarithmic de Rham complex $C_k^\bullet$ of $\Endb\mathcal V_k$ with filtration
\[
  F^p C_k^q=F^{p-q}\Endb\mathcal V_k\otimes \Omega^q_{X_k/A_k}(\log D_k).
\]
Its graded differential is $[\theta_k,\cdot]$, so
\[
  \mathscr D_k:=\mathbb H^0(X_k,\Gr_F C_k^\bullet) =\{s\in H^0(X_k,\Endb E_k)\mid [\theta_k,s]=0\}.
\]

Put $\V_U=(i|_U)^*\V_\C$ and $P=H^0(U,\End\V_U)$.
Under the projection $r\colon X_k\to X$, the induced connection $\nabla_k^{\End}$ makes $r_*(\Endb\mathcal V_k)$ a flat logarithmic bundle on $X$.
Its local system on $U$ is $(\End\V_U)\otimes_\C A_k$, since pullback by $f_k$ preserves the constant transition matrices of flat frames.
The residues of $r_*\nabla_k^{\End}$ along $D$ reduce modulo $t$ to those of $\nabla_0^{\End}$, which are nilpotent.
Since $t^{k+1}=0$, they are themselves nilpotent.

By \cite[Ch.~II, Proposition~5.2]{DeligneReg}, this is the canonical extension.
Hence all flat sections extend uniquely and are algebraic by GAGA.
Consequently,
\[
  \mathbb H^0(X_k,C_k^\bullet) \simeq P\otimes_\C A_k, \qquad \dim_\C\mathbb H^0(X_k,C_k^\bullet) =(k+1)\dim_\C P.
\]
The spectral sequence associated with the Hodge filtration therefore gives
\begin{equation}\label{eq:comparison}
  (k+1)\dim_\C P \leq \dim_\C\mathbb H^0(X_k,\Gr_F C_k^\bullet) =\dim_\C\mathscr D_k.
\end{equation}
For $k=0$ equality follows from logarithmic Hodge--de Rham degeneration at $E_1$,
  since $\End\V_U$ comes from a $\Q$PVHS with unipotent local monodromy \cite[Example~3.11 and Theorem~3.13]{Schuermann}.

For $k\geq1$, local freeness identifies the kernel of reduction on the Higgs complex with the central complex multiplied by $t^k$.
Taking degree zero gives an exact sequence
\[
  0\longrightarrow\mathscr D_0 \xrightarrow{\ t^k\ }\mathscr D_k \longrightarrow\mathscr D_{k-1},
\]
where $\mathscr D_{k-1}$ corresponds to the reduction of $f_k$.
By induction and \eqref{eq:comparison},
\[
  (k+1)\dim_\C P \leq\dim_\C\mathscr D_k \leq\dim_\C\mathscr D_{k-1}+\dim_\C\mathscr D_0 \leq(k+1)\dim_\C\mathscr D_0 =(k+1)\dim_\C P.
\]
Thus equality holds throughout, and $\mathscr D_k\to\mathscr D_{k-1}$ is surjective.

\smallskip\noindent
\emph{Step~2. Smoothness.}
By integrability of the ambient Higgs field, contraction with $f_k^*\overline\theta$ induces $f_k^*\overline\theta\colon T^1(f_k)\longrightarrow\mathscr D_k.$
Let $\pr_{n,0}$ denote the projection onto the block from $E_k^{n,0}$ to $E_k^{n-1,1}$.
Then
\[
  \pr_{n,0}\circ f_k^*\overline\theta =f_k^*\overline\theta^{\,n,0}=:b_k,
\]
which is invertible since it reduces to $b$.
Hence the composite
\[
  T^1(f_k)\xrightarrow{\ f_k^*\overline\theta\ } \mathscr D_k \xrightarrow{\ b_k^{-1}\pr_{n,0}\ }T^1(f_k)
\]
is the identity.
Both arrows commute with reduction, so Step~1 gives a surjection
\[
  T^1(f_k)\twoheadrightarrow T^1(f_{k-1}).
\]
Hence, the deformation functor represented by the formal completion of $\cH_i$ at $[i]$ satisfies the $T^1$-lifting property.
Hence $\cH_i$ is smooth at $[i]$ by the $T^1$-lifting theorem \cite{Ran,FM}.
The dimension formula \eqref{eq:N} follows from \eqref{eq:tangent} and \eqref{eq:b}.
\end{proof}

We briefly recall the construction of bi-Hom schemes following \cite[\S~4.2]{CHSZ}.
We shall prove that every unobstructed bi-Hom scheme gives rise to a WP totally geodesic subvariety of $\M$.

Let $f\colon U\to\M$ be a non-rigid morphism from a smooth quasi-projective variety.
Let $H_1^\circ$ be a resolution of an irreducible component of $\operatorname{Mor}(U,\M)$ containing $[f]$.
The evaluation morphism
\[
  U\times H_1^\circ\longrightarrow\M
\]
induces, for a general $u\in U$, a morphism $f_u\colon H_1^\circ\to\M$.
Similarly, let $H_2^\circ$ be a resolution of an irreducible component of $\operatorname{Mor}(H_1^\circ,\M)$ containing $[f_u]$.
This gives the \textbf{bi-evaluation morphism}
\[
  \gamma\colon H_1^\circ\times H_2^\circ\longrightarrow\M,
\]
which is maximal in the sense of \cite[Definition~4.1.1 and Proposition~4.2.12]{CHSZ}.
The product $H_1^\circ\times H_2^\circ$ is called the \textbf{bi-Hom scheme}.

Consider a logarithmic extension
\[
  \gamma\colon(H_1,S_1)\times(H_2,S_2) \longrightarrow(\Mb,\Delta),
\]
where $(H_j,S_j)$ are smooth projective log pairs with $H_j^\circ=H_j\setminus S_j$.
For $a\in H_1^\circ$ and $b\in H_2^\circ$, put
\[
  i_b:=\gamma|_{H_1\times\{b\}},\qquad i_a:=\gamma|_{\{a\}\times H_2}.
\]

The \textbf{unobstructedness conjecture} of Chen, Hu, Sun and Zuo \cite[Conjecture~5.1.1]{CHSZ} predicts
  that the logarithmic deformations of both slices are unobstructed and that, on the interior, the natural maps induce isomorphisms
\begin{equation}\label{eq:biHom} \begin{aligned}
  T_bH_2^\circ &\iso H^0(H_1,i_b^*T_{\Mb}(-\log\Delta)),\\
  T_aH_1^\circ &\iso H^0(H_2,i_a^*T_{\Mb}(-\log\Delta)).
\end{aligned} \end{equation}

\begin{proposition}\label{prop:biHom}
Assume the unobstructedness conjecture for a bi-Hom scheme.
Then the Zariski closure of the bi-evaluation image is WP totally geodesic.
\end{proposition}

\begin{proof}
Put
\[
  Z=\zar{\gamma(H_1^\circ\times H_2^\circ)}
\]
and let $\W$ be the subvariation of $\gamma^*\V_\C$ generated by the top Hodge line.
The rank identity in the proof of \cite[Proposition~5.2.1]{CHSZ} gives
\[
  \rk\W^{n-1,1} =\dim H_1^\circ+\dim H_2^\circ.
\]
Since $\gamma$ is generically finite onto its image, \eqref{eq:localspan} gives
\[
  \rk\W_{Z_{\sm}}^{n-1,1} =\rk\W^{n-1,1}=\dim Z.
\]
Thus $Z_{\sm}$ is WP totally geodesic by Proposition~\ref{prop:main}.
\end{proof}

\subsection{From unobstructedness to finiteness}\label{sec:finite}

\begin{proposition}\label{prop:conditional}
Assume \eqref{eq:KS} and suppose the maximal algebraic WP loci have bounded degree.
If $H_\M$ is almost simple, then there are only finitely many such loci.
\end{proposition}

\begin{proof}
Suppose there are infinitely many maximal algebraic WP loci.
By the degree bound and \cite[Lemma~5.9]{Urbanik}, their reduced closures have only finitely many Hilbert polynomials.
The Hilbert scheme thus yields a flat family $\mathcal Y\subset T\times\Mb$ over a smooth irreducible base $T$ with $\dim T>0$.
Its fibres are integral of dimension $\ell$, and a Zariski dense set of them are closures of maximal algebraic WP loci.

Take a projective log resolution $\mathcal X\to\mathcal Y$ with respect to the boundary induced by $\Delta$ \cite{Hironaka}, and denote the induced morphisms by
\[
  \begin{tikzcd}
    (\mathcal X,\mathcal D) \arrow[r,"j"] \arrow[d,"p"'] & (\Mb,\Delta)\\
    T &
  \end{tikzcd}
\]
where $\mathcal D=(j^{-1}\Delta)_{\red}$.
After shrinking $T$, we may assume that $p$ is smooth, $\mathcal D$ is a relative simple normal crossing divisor,
  and each $\mathcal X_t\to\mathcal Y_t$ is birational.

\smallskip\noindent
\emph{Step~1. A transverse deformation.}
Let $\mathcal X^\circ\subset\mathcal X\setminus\mathcal D$ be the Zariski open subset on
  which both $dj$ and its restriction to $T_{\mathcal X/T}$ have maximal rank.
Thus on $\mathcal X^\circ$ we have
\begin{equation}\label{eq:transverse}
  \rk dj>\ell=\rk(dj|_{T_{\mathcal X/T}}).
\end{equation}
Since $p(\mathcal X^\circ)$ is open in $T$, we may choose $t\in p(\mathcal X^\circ)$
  such that $j(\mathcal X_t)=\overline Z$ for some maximal algebraic WP locus $Z$.
Put
\[
  (X,D)=(\mathcal X_t,\mathcal D_t),\qquad i=j_t,\qquad U=X\setminus D.
\]

The flat projector onto $\W_U$ from Lemma~\ref{lem:orbit} extends over $X$ \cite[Ch.~II,
  Proposition~5.2(d)]{DeligneReg} and preserves the extended Hodge filtration.
It induces a splitting
\[
  \cG=\cG_U\oplus\cR,\qquad \cG_U=(\overline W_U^{n,0})^\vee \otimes\overline W_U^{n-1,1},
\]
where $\cG$ is defined in \eqref{eq:b} and bars denote extended Hodge bundles.
On the dense open where $i$ is an isomorphism onto an open subset of $Z_{\sm}$,
  \eqref{eq:localspan} and Proposition~\ref{prop:main} identify $TU$ with $\cG_U$ via $b\circ di$.
Hence
\[
  q:=\pr_{\cR}\circ b\colon\cF\longrightarrow\cR
\]
has kernel of rank $\ell$ and satisfies $q\circ\dl i=0$ on $X$ by density.

The relative logarithmic tangent sequence
\[
  0\longrightarrow T_X(-\log D)\longrightarrow T_{\mathcal X}(-\log\mathcal D)|_X\longrightarrow T_tT\otimes\cO_X\longrightarrow0
\]
therefore induces a factorization
\[
  \begin{tikzcd}[column sep=1.5em,row sep=1.8em]
    0\arrow[r] & T_X(-\log D)\arrow[r] & T_{\mathcal X}(-\log\mathcal D)|_X \arrow[r,"dp"]\arrow[d,"q\circ\dl j"'] & T_tT\otimes\cO_X\arrow[r]\arrow[dl,dashed] & 0\\
    && \cR &&
  \end{tikzcd}
\]
The resulting map $T_tT\to H^0(X,\cR)$ is nonzero by \eqref{eq:transverse}, since $\rk dj>\rk\ker q$ at a general point of $U$.
By Proposition~\ref{prop:smooth}, we may take a smooth connected affine open neighbourhood $\cH$ of $h_0=[i]$ in $\cH_i$ with
\[
  \dim\cH=h^0(X,\cG)\geq h^0(X,\cR)>0.
\]

\smallskip\noindent
\emph{Step~2. The first Higgs map of the evaluation morphism.}
By \eqref{eq:Hom}, evaluation restricts to a morphism
\[
  \gamma\colon U\times\cH\longrightarrow\M,\qquad (u,h)\longmapsto h(u).
\]
By Lemma~\ref{lem:orbit} and \cite[Proposition~3]{VZ}, the subvariation of $\gamma^*\V_\C$ generated by the top Hodge line has a decomposition
\[
  \W=\W_1\boxtimes\W_2
\]
with irreducible polarized complex factors.
For $\nu=1,2$, let $L_\nu$ and $N_\nu$ denote the highest Hodge bundle of $\W_\nu$ and the one immediately below it, respectively.
Both $L_\nu$ are lines since $\W^{n,0}=L_1\boxtimes L_2$ has rank one.
Put $\mathcal K_\nu=L_\nu^\vee\otimes N_\nu$.
Let $p_1$ and $p_2$ denote the two projections. The first Higgs map is
\begin{equation}\label{eq:product}
  \theta_\gamma^{n,0} =p_1^*\alpha_1\oplus p_2^*\alpha_2\colon p_1^*TU\oplus p_2^*T\cH\longrightarrow p_1^*\mathcal K_1\oplus p_2^*\mathcal K_2.
\end{equation}

We claim that $\theta_\gamma^{n,0}$ is generically an isomorphism.

On $U\times\{h_0\}$, the irreducible summand $\W_1\otimes L_{2,h_0}$ contains the top Hodge line, hence equals $\W_U$.
Thus $\mathcal K_1=\cG_U|_U$ and $\alpha_1=b\circ di$ is generically an isomorphism.

On the same slice, $\W_2$ is constant and $\W_1$ has unipotent local monodromy by the description of $\W_U$.
Canonical extension preserves the polarized splitting along $\W$ and commutes with tensoring by a constant Hodge structure.
Hence $\mathcal K_{2,h_0}\otimes\cO_X$ is a direct summand of $\cG$.
Taking constant sections gives an injection $\iota$ in the following diagram:
\[
  \begin{tikzcd}[column sep=large,row sep=2em]
    T_{h_0}\cH \arrow[r,"\alpha_{2,h_0}"] \arrow[d,equal] & \mathcal K_{2,h_0}\arrow[d,hook,"\iota"]\\
    H^0(X,\cF)\arrow[r,"H^0(b)"',"\sim"] & H^0(X,\cG).
  \end{tikzcd}
\]
Indeed, under \eqref{eq:tangent}, we have $d\gamma_{(u,h_0)}(0,v)=v(u)$ for $u\in U$.
Thus \eqref{eq:product} gives $\iota\circ\alpha_{2,h_0}=H^0(b)$ by density.
Since $H^0(b)$ is an isomorphism and $\iota$ is injective, $\alpha_2$ is an isomorphism at $h_0$ and hence generically.

\smallskip\noindent
\emph{Step~3. The image.}
By Step~2, $\theta_\gamma^{n,0}$ is generically an isomorphism.
Hence $d\gamma$ is generically injective, and the Zariski closure $B:=\zar{\gamma(U\times\cH)}$ contains $Z$ and satisfies
\begin{equation}\label{eq:image}
  \dim B=\ell+\dim\cH=\rk\W^{n-1,1}>\ell.
\end{equation}
Near a general point $x$, $\gamma$ is biholomorphic onto an open subset of $B_{\sm}$.
In compatible flat frames, \eqref{eq:localspan} gives
\[
  W_x=(W_{B_{\sm}})_{\gamma(x)}.
\]
By \eqref{eq:image} and Proposition~\ref{prop:main}, $B_{\sm}$ is WP totally geodesic.

If $B=\M$, then $\gamma$ is dominant and generically finite, hence finite \'etale over a dense open subset.
It follows that $\gamma_*\pi_1(U\times\cH)$ has finite index in $\pi_1(\M)$, whence
\[
  H_{U\times\cH}=H_\M.
\]
Since $\pi_1(U)$ is a normal subgroup of $\pi_1(U\times\cH)$, we have $H_U\triangleleft H_\M$.
However, at a general $u\in U$, for $0\ne\Omega\in L_{i(u)}$, Lemma~\ref{lem:orbit} and Proposition~\ref{prop:main} give
\[
  0<\ell=\dim(\gh_U^{-1,1}\Omega) <\dim\M=\dim(\gh_\M^{-1,1}\Omega).
\]
Thus $H_U$ is a nontrivial proper connected normal subgroup of $H_\M$, contradicting almost simplicity.

Consequently, $Z\subsetneq B\subsetneq\M$, contrary to the maximality of $Z$.
\end{proof}

\begin{proof}[Proof of Theorem~\ref{thm:finiteness}]
For $m\geq2$, \eqref{eq:full} and \eqref{eq:fullmon} give $H_\M=G_{\mathrm{pol}}$, which is almost simple.
Apply Proposition~\ref{prop:conditional} with Theorem~\ref{thm:boundedness}.
\end{proof}

\section{Four families of Calabi--Yau hypersurfaces}\label{sec:examples}

In this section, we explain in detail how hypersurfaces in weighted projective spaces give rise
  to WP totally geodesic subvarieties of moduli spaces of polarized Calabi--Yau threefolds.
We then present four explicit examples and investigate the dimensions and maximality of the resulting algebraic WP loci.

\subsection{Hypersurfaces in separated variables}\label{sec:separated}

Give $(x,y,z)$ and $(u,v)$ weights $\mathbf a=(a_1,a_2,a_3)\in\Z_{>0}^3$ and $\mathbf b=(b_1,b_2)\in\Z_{>0}^2$, respectively.
Put
\[
  |\mathbf a|=a_1+a_2+a_3,\qquad |\mathbf b|=b_1+b_2,\qquad d=|\mathbf a|+|\mathbf b|.
\]
Let $S:=\C[x,y,z,u,v]$ and
\[
  S_j:=\{F\in S\mid F\text{ is weighted homogeneous and }\deg_{\mathbf a,\mathbf b} F=j\}.
\]
Then $S=\bigoplus_{j\ge0}S_j$.
Let $U\subset\PP(S_d)$ parametrize well-formed quasismooth hypersurfaces
  $X_F=\{F=0\}\subset\PP(\mathbf a,\mathbf b)$ \cite[Definitions~2.1, 2.3 and~2.6]{Przyjalkowski}.

Assume that the universal family over $U$ admits a simultaneous projective crepant
  resolution by smooth Calabi--Yau threefolds $Y_F$ with a relative polarization.
In the smooth case, take $Y_F=X_F$.
After a finite \'etale base change $\widetilde U\to U$, we fix a level structure and denote the resulting classifying map by
\[
  \rho\colon\widetilde U\longrightarrow\M.
\]

\begin{definition}\label{def:separated}
A polynomial $F\in S_d$ is said to be of \textbf{separated form} if
\[
  F=f(x,y,z)+g(u,v)
\]
for some weighted homogeneous polynomials $f$ and $g$ of degree $d$.
Put
\[
  U_{\mathrm{sep}} :=U\cap\PP\bigl(\C[x,y,z]_d\oplus\C[u,v]_d\bigr).
\]
We call the reduced Zariski closure
\[
  Z:=\zar{\rho(\widetilde U_{\mathrm{sep}})}\subset\M
\]
the \textbf{separated locus}.
\end{definition}

For each $k\mid d$, let $\mu_k$ fix $x,y,z$ and act on $u,v$ by
\[
  \zeta\cdot(u,v)=(\zeta^{b_1}u,\zeta^{b_2}v), \qquad \zeta\in\mu_k.
\]
The invariant subspace of $S_d$ is
\[
  S_d^{\mu_k} =\bigoplus_{\substack{0\leq j\leq d\\ k\mid j}} \C[x,y,z]_j\otimes\C[u,v]_{d-j}.
\]
Put
\[
  U_k:=U\cap\PP(S_d^{\mu_k}),\qquad Z_k:=\zar{\rho(\widetilde U_k)}.
\]
Here the $\widetilde U_k$ are compatible irreducible components of the inverse images of $U_k$ dominating $U_k$.
In particular, $U_d=U_{\mathrm{sep}}$ and
\[
  Z_d\subseteq Z_k\subseteq Z_1,
\]
where $Z_1$ is the full polynomial locus.

For a weighted homogeneous polynomial $h\in\C[t_1,\ldots,t_r]$, define its graded \textbf{Jacobian ring} by
\[
  R_h:=\frac{\C[t_1,\ldots,t_r]} {\left(\frac{\partial h}{\partial t_1},\ldots, \frac{\partial h}{\partial t_r}\right)} =\bigoplus_{j\geq0}(R_h)_j.
\]
For the use of Jacobian rings in the study of Hodge structures and period maps, see \cite{Dolgachev,HLYY}.
If $F=f(x,y,z)+g(u,v)$ is of separated form, then $R_F\simeq R_f\otimes_\C R_g$ as graded algebras.
In particular,
\begin{equation}\label{eq:separated-ring}
  (R_F)_d=\bigoplus_{j=0}^d E_j,\qquad E_j:=(R_f)_j\otimes_\C(R_g)_{d-j}.
\end{equation}
Throughout this section, we assume $U_{\mathrm{sep}}\ne\varnothing$ and put
\[
  p:=\dim(R_f)_d>0,\qquad q:=\dim(R_g)_d>0.
\]

We now give a dimension formula for the Calabi--Yau loci $Z_k$ arising from the separation
  of variables above and we prove that their smooth loci are WP totally geodesic.

\begin{proposition}\label{prop:separated-wp}
For every $k\mid d$, the subvariety $Z_k$ is an algebraic WP locus, and
\begin{align}\label{eq:dimZk}
  \dim Z_k=\sum_{\substack{0\leq j\leq d\\ k\mid j}}\dim E_j, \qquad \dim Z=p+q.
\end{align}
\end{proposition}

\begin{proof}
Let $\widetilde F\in\widetilde U_k$ lie over $[F]\in U_k$, and let $\pi_F\colon Y_F\longrightarrow X_F$ be the chosen crepant resolution.
Since $\pi_F$ is crepant, the top Hodge line satisfies
\[
  L_{[Y_F]}=H^{3,0}(Y_F) =\pi_F^*H^{3,0}(X_F) \subseteq\pi_F^*H^3(X_F,\C).
\]
Since $X_F$ has only quotient singularities, it satisfies rational Poincar\'e duality.
The degree formula thus gives a polarized embedding
\[
  \pi_F^*\colon H^3(X_F,\C)\hookrightarrow H^3(Y_F,\C).
\]
As $\widetilde F$ varies, these embeddings define a polarized sub-VHS $\V$ containing $L$.

The action of $\mu_k$ on $X_F$ induces an action on $\V$.
Let $\chi_L(\zeta)=\zeta^{|\mathbf b|}$ be its character on $L$ and let $\V_{\chi_L}\subseteq\V$ denote the corresponding eigenspace.
Thus $\V_{\chi_L}$ is a polarized complex sub-VHS containing $L$.

By the Griffiths--Steenbrink residue description \cite[Theorem~4.3.2]{Dolgachev}, \cite[\S~5]{HK}, we have a $\mu_k$-equivariant isomorphism
\[
  H^{2,1}(X_F)\simeq (R_F)_d\otimes H^{3,0}(X_F).
\]
Taking the $\chi_L$-eigenspaces and choosing a generator $\Omega$ of $L$ gives
\[
  (\V_{\chi_L}^{2,1})_{\widetilde F} \simeq (R_F)_d^{\mu_k}.
\]
For a polynomial deformation $F+tA$ with $A\in S_d^{\mu_k}$, differentiating $1/(F+tA)$ at $t=0$ gives $-A/F^2$.
Thus the first Higgs map is given by
\[
  \theta\Omega(A)=-(A\bmod J_F)\in(R_F)_d^{\mu_k},
\]
where $J_F$ is the Jacobian ideal of $F$.
We prove that at a general point $\widetilde F\in\widetilde U_k$,
\[
  \theta\Omega\bigl(d\rho(T_{\widetilde F}\widetilde U_k)\bigr) =(R_F)_d^{\mu_k} =(\V_{\chi_L}^{2,1})_{\widetilde F}.
\]
Indeed, for any $[A]\in(R_F)_d^{\mu_k}$, its average
\[
  A'=\frac{1}{k}\sum_{\zeta\in\mu_k}\zeta^*A \in S_d^{\mu_k}
\]
satisfies $[A']=[A]$.
Thus the natural map $S_d^{\mu_k}\to(R_F)_d^{\mu_k}$ is surjective.

By local Torelli and generic smoothness, $\dim Z_k=\rk\V_{\chi_L}^{2,1}$ at a general point of $\widetilde U_k$.
We may compute this rank at a separated equation $F=f+g$.

The action of $\zeta\in\mu_k$ on $E_j=(R_f)_j\otimes(R_g)_{d-j}$ is multiplication by $\zeta^{d-j}$.
Since $k\mid d$, \eqref{eq:separated-ring} gives
\[
  (R_F)_d^{\mu_k} =\bigoplus_{\substack{0\leq j\leq d\\ k\mid j}}E_j.
\]
Consequently, the dimension equality \eqref{eq:dimZk} holds.

Put $B=(Z_k)_{\sm}$.
On a local holomorphic section of $\rho|_{\widetilde U_k}$ over a general point of $B$,
  the inclusion $L\subset\V_{\chi_L}$ and \eqref{eq:localspan} give
\[
  \dim B\leq\rk\W_B^{2,1}\leq\rk\V_{\chi_L}^{2,1}=\dim B.
\]
Thus the WP claim holds by Proposition~\ref{prop:main}.
\end{proof}

\begin{corollary}\label{cor:weighted-finiteness}
Fix a moduli space $\M$ of polarized Calabi--Yau threefolds with level structure.
There are only finitely many WP loci $Z_k\subseteq\M$ arising from the construction of Proposition~\ref{prop:separated-wp}.
\end{corollary}

\begin{proof}
By \cite[Theorem~4.1]{JK}, there are only finitely many possible weight systems $(\mathbf a,\mathbf b)$.
Each choice determines the degree $d=|\mathbf a|+|\mathbf b|$ and the parameter space $U$ of well-formed quasismooth hypersurfaces.
Since $k\mid d$, there are only finitely many possibilities for $U_k=U\cap\PP(S_d^{\mu_k})$.

Fix such a $U_k$.
Since the polarization degree and level are fixed, \cite[Corollaries~4.4 and~4.5]{Szendroi} implies
  that the crepant resolutions of each $X_F$, $[F]\in U_k$, give rise to only finitely many points of $\M$.

Suppose that $U_k$ gives rise to infinitely many distinct WP loci $Z^{(i)}\subseteq\M$, $i\geq1$.
For each $i$, we have dominant morphisms
\[
  U_k\xleftarrow{\ \pi_i\ }\widetilde U_{k,i} \xrightarrow{\ \rho_i\ } Z^{(i)}.
\]
By Proposition~\ref{prop:separated-wp}, all $Z^{(i)}$ have the same dimension.
Hence irreducibility gives
\[
  Z^{(i)}\nsubseteq\bigcup_{j<i}Z^{(j)}.
\]
By Chevalley's theorem, there exists a nonempty Zariski open subset
\[
  U_i^\circ\subseteq \pi_i\left(\rho_i^{-1} \left(Z^{(i)}\setminus\bigcup_{j<i}Z^{(j)}\right)\right).
\]
Since $U_k$ is irreducible, we may choose
\[
  [F]\in\bigcap_{i\geq1}U_i^\circ.
\]
Then $X_F$ determines infinitely many distinct points of $\M$, a contradiction.
\end{proof}

\begin{proposition}\label{prop:separated-product}
Let $Z=Z_d$ be the WP locus of Proposition~\ref{prop:separated-wp}, with the restricted WP metric $g_{\WP}$.
Assume that $p,q>0$.
Then the following hold.
\begin{enumerate}
  \item We have $|\mathbf a|\geq|\mathbf b|$.
    If equality holds, then $q=1$.

  \item Near a general point, $(Z,g_{\WP})$ is locally isometric to
    \[ \begin{cases}
      \mathbb B^p\times\mathbb B^q & \text{if }|\mathbf a|>|\mathbf b|,\\
      D_{\mathrm{IV},p}\times\mathbb H & \text{if }|\mathbf a|=|\mathbf b|,
    \end{cases} \]
    with the invariant metrics.

  \item There exists a dominant generically finite morphism
    \[
      B_1\times B_2\longrightarrow Z,
    \]
    where $B_1$ and $B_2$ are smooth quasi-projective varieties of dimensions $p$ and $q$, respectively.

  \item The two factors in (iii) correspond to varying $f$ and $g$, respectively.
    Each factor slice is WP totally geodesic in $\M$.
\end{enumerate}
\end{proposition}

\begin{proof}
\emph{(i) The weight inequality.}
Let $ P_f(t)=\sum_{j\geq0}\dim(R_f)_j\,t^j$ and $ P_g(t)=\sum_{j\geq0}\dim(R_g)_j\,t^j$ be the Hilbert polynomials of $R_f$ and $R_g$ respectively.
Those polynomials are both monic.
By \cite[\S~4.4.4, p.~69]{Dolgachev}, we have
\[
  \deg P_f=3d-2|\mathbf a| \qquad\text{and}\qquad \deg P_g=2d-2|\mathbf b|=2|\mathbf a|,
\]
respectively.
Since $q=\dim(R_g)_d>0$, we have $d=|\mathbf a|+|\mathbf b|\leq2|\mathbf a|$.
Hence $|\mathbf a|\geq|\mathbf b|$.
If $|\mathbf a|=|\mathbf b|$, we have $q=1$ since $P_g(t)$ is monic.

\smallskip\noindent
\emph{(ii) The local product structure.}
Fix a general pair $(f,g)$.
Choose affine slices $S_f\subset\C[x,y,z]_d$ and $S_g\subset\C[u,v]_d$ through $f$ and $g$,
  respectively, such that the natural quotient maps induce isomorphisms
\[
  T_fS_f\simeq(R_f)_d=E_d,\qquad T_gS_g\simeq(R_g)_d=E_0.
\]
By the proof of Proposition~\ref{prop:separated-wp} with $k=d$, we have
\[
  \theta\Omega(TZ)=E_d\oplus E_0.
\]
Thus, the family $F=f+g$ induces a local biholomorphism from $S_f\times S_g$ to $Z_{\sm}$.

\smallskip\noindent
\emph{Step~1. Factorization of the top Hodge form.}
Consider the surface and curve
\[
  X_f:=\{r^d=f\}\subset\PP(\mathbf a,1),\qquad X_g:=\{w^d=-g\}\subset\PP(\mathbf b,1).
\]
For weighted homogeneous coordinates $z_0,\ldots,z_m$ of weights $c_0,\ldots,c_m$, the weighted volume form is
\[
  \eta_{\mathbf c} =\iota_{\mathcal E_{\mathbf c}} (\mathrm dz_0\wedge\cdots\wedge\mathrm dz_m), \qquad \mathcal E_{\mathbf c} =\sum_{i=0}^m c_i z_i\frac{\partial}{\partial z_i},
\]
where $\mathcal E_{\mathbf c}$ is the weighted Euler vector field.
The form $\eta_{\mathbf c}$ has weighted degree $|\mathbf c|$.

By the weighted residue \cite[\S~4.3]{Dolgachev}, consider the holomorphic forms
\[
  \Omega_f=\Res_{X_f} \frac{r^{|\mathbf b|-1}\eta_{(\mathbf a,1)}}{r^d-f} \in H^{2,0}(X_f),\qquad \Omega_g=\Res_{X_g} \frac{w^{|\mathbf a|-1}\eta_{(\mathbf b,1)}}{w^d+g} \in H^{1,0}(X_g).
\]
On the affine charts $r=1$ and $w=1$, respectively, we have, up to sign,
\[
  \Omega_f=\Res_{f=1} \frac{\mathrm dx\wedge\mathrm dy\wedge\mathrm dz}{f-1}, \qquad \Omega_g=\Res_{g=-1} \frac{\mathrm du\wedge\mathrm dv}{g+1}.
\]

There is a generically finite map
\[
  \pi\colon\{f=1\}\times\{g=-1\} \longrightarrow X_F\cap\{f\ne0\}
\]
of degree $d$.
We claim that
\begin{equation}\label{eq:residue-product}
  \pi^*\Omega=\pm d\,\Omega_f\wedge\Omega_g, \quad \text{where}\quad\Omega=\Res_{X_F}\frac{\eta_{(\mathbf a,\mathbf b)}}{F}.
\end{equation}
Indeed, write locally $\mathrm dx\wedge\mathrm dy\wedge\mathrm dz =\mathrm df\wedge\alpha$ so that $\alpha|_{f=1}=\pm\Omega_f$.
By Euler's identity $\mathcal E_{(\mathbf a,\mathbf b)}(f)=d\,f$, we obtain
\[
  \left.\frac{\eta_{(\mathbf a,\mathbf b)}}{F}\right|_{f=1} =d\,\alpha\wedge \frac{\mathrm du\wedge\mathrm dv}{1+g}.
\]
Taking residues along $g=-1$ gives \eqref{eq:residue-product}.

\smallskip\noindent
\emph{Step~2. Splitting of the WP metric.}
By \eqref{eq:residue-product}, the degree formula and Fubini's theorem give
\[
  \|\Omega\|^2=c\,\|\Omega_f\|^2\|\Omega_g\|^2
\]
for a constant $c>0$ independent of $f$ and $g$.
Thus \eqref{eq:metric} gives
\[
  g_{\WP}|_Z=g_1\oplus g_2, \qquad g_1=-\partial\bar\partial\log\|\Omega_f\|^2, \qquad g_2=-\partial\bar\partial\log\|\Omega_g\|^2.
\]
It remains to identify the two factors.

\smallskip\noindent
\emph{Step~3. Hodge numbers of the eigenspaces.}
Consider the $\mu_d$-actions on $X_f$ and $X_g$ given by scaling $r$ and $w$, respectively.
The characters on $\Omega_f$ and $\Omega_g$ are
\[
  \chi_f(\zeta)=\zeta^{|\mathbf b|},\qquad \chi_g(\zeta)=\zeta^{|\mathbf a|}.
\]
We claim that
\begin{align}
  H_{\mathrm{prim}}^{2-j,j}(X_f)_{\chi_f} &\simeq(R_f)_{jd},\qquad j=0,1,2, \label{eq:eigen-f}\\
  H^{1-j,j}(X_g)_{\chi_g} &\simeq(R_g)_{jd},\qquad j=0,1. \label{eq:eigen-g}
\end{align}

Indeed, the Jacobian ring of $r^d-f$ is
\[
  R_{r^d-f}=R_f\otimes\C[r]/(r^{d-1}).
\]
By the weighted residue description \cite[Theorem~4.3.2]{Dolgachev}, \cite[\S~5]{HK}, the $(2-j,j)$-part is represented by residues of the form
\[
  \Res_{X_f} \frac{A(x,y,z)r^\ell\eta_{(\mathbf a,1)}} {(r^d-f)^{j+1}}.
\]
Since $0\leq\ell\leq d-2$, the character condition $\zeta^{\ell+1}=\chi_f(\zeta)$ forces $\ell=|\mathbf b|-1$.
Hence
\[
  \deg A=(j+1)d-|\mathbf a|-1-\ell=jd,
\]
proving \eqref{eq:eigen-f}.
The same argument gives \eqref{eq:eigen-g}.

By (i), the highest nonzero degree of $R_f$ is
\[
  3d-2|\mathbf a|=2d+|\mathbf b|-|\mathbf a|.
\]
Consequently,
\[ \dim(R_f)_{2d}= \begin{cases}
  0 & \text{if }|\mathbf a|>|\mathbf b|,\\
  1 & \text{if }|\mathbf a|=|\mathbf b|.
\end{cases} \]

\smallskip\noindent
\emph{Step~4. Identification of the period domains.}
If $|\mathbf a|>|\mathbf b|$, both characters are nonreal, and the corresponding complex Hodge structures have Hodge numbers $(1,p,0)$ and $(1,q)$.
Their period domains are the balls of positive lines for the Hermitian forms of signatures $(1,p)$ and $(1,q)$, respectively.

If $|\mathbf a|=|\mathbf b|$, both characters have order two and $q=1$ by (i).
The corresponding real Hodge structures have Hodge numbers $(1,p,1)$ and $(1,1)$, with period domains
\[
  D_{\mathrm{IV},p} =\frac{\SO_0(2,p)}{\SO(2)\times\SO(p)} \qquad\text{and}\qquad \mathbb H,
\]
respectively.

By \eqref{eq:eigen-f} and \eqref{eq:eigen-g}, both period maps of $S_f$ and $S_g$ are local biholomorphisms.
Since their WP metrics are induced by the respective top Hodge lines, the asserted local isometry follows from Step~2.

\smallskip\noindent
\emph{(iii) Domination by a product.}
After shrinking the affine slices $S_f$ and $S_g$ in \textup{(ii)} to nonempty Zariski open subsets parametrizing quasismooth forms, we have a morphism
\[
  S_f\times S_g\longrightarrow U_{\mathrm{sep}}, \qquad (f',g')\longmapsto[f'+g'].
\]
Let $T$ be the connected component of
\[
  (S_f\times S_g)\times_{U_{\mathrm{sep}}} \widetilde U_{\mathrm{sep}}
\]
containing the chosen lift of $(f,g)$.
Since $T\to S_f\times S_g$ is finite \'etale, it corresponds to a finite-index subgroup
\[
  H\subseteq\pi_1(S_f)\times\pi_1(S_g).
\]
The subgroups
\[
  H_1=H\cap\pi_1(S_f),\qquad H_2=H\cap\pi_1(S_g)
\]
have finite index in their respective factors and satisfy $H_1\times H_2\subseteq H$.
By the Riemann existence theorem, the corresponding finite \'etale covers $B_1\to S_f$ and $B_2\to S_g$ induce a finite \'etale surjection $B_1\times B_2\to T$.

By \textup{(ii)}, the composite
\[
  B_1\times B_2\longrightarrow T \longrightarrow\widetilde U_{\mathrm{sep}} \xrightarrow{\ \rho\ } Z
\]
has generic rank $p+q=\dim Z$, hence is dominant and generically finite.

\smallskip\noindent
\emph{(iv) Total geodesy of the slices.}
This follows directly from (ii) and (iii).
\end{proof}

\subsection{A maximal family of quintics}\label{sec:quintic}
Let $\M$ be the moduli space of smooth quintic threefolds in $\PP^4$ with level structure.
Then
\[
  \dim\M=\binom94-1-\dim\operatorname{PGL}_5=101.
\]
Consider the separated locus $Z\subset\M$ defined by
\[
  f_5(x,y,z)+g_5(u,v)=0.
\]
This is the non-rigid family of Viehweg and Zuo \cite[Proposition~6.4]{VZCM}, \cite[Proposition~17]{VZ}.
By Proposition~\ref{prop:separated-product}, $Z$ is WP totally geodesic and generically finitely dominated by a product $B_1\times B_2$.
The two factors parametrize smooth plane quintics and configurations of five distinct points on $\PP^1$, respectively \cite[\S~5.4]{CHSZ}.
Thus $\dim Z=14$.

In the next subsection, we show that $Z$ is a maximal algebraic WP locus in $\M$ (Proposition~\ref{prop:examples-maximal}). 

Recall by Theorem~\ref{thm:weak}, $Z\subsetneq \M$ is weakly special. Even if $Z$ is maximal as a WP totally geodesic subvariety, we shall that $Z$ is \textbf{not maximal} among the proper special subvarieties of $\M$ in the sense of \cite[Lemma~4.7]{BKU}.

Consider the locus $Y\subsetneq \M$ of smooth quintics of the form
\[
  f_5(x,y,z)+uG_4(x,y,z,u,v)=0.
\]
After a linear change of coordinates in $(u,v)$, we may assume that $u\mid g_5$.
Thus we have
\[
  \dim Y\geq 90-\dim\operatorname{PGL}_5=66>14=\dim Z.
\]

It suffices to prove that $Y$ has strict smaller generic Mumford-Tate group than $G_\M$. Let $X$ be the Calabi--Yau threefold corresponding to a very general point $o\in Y$. The hyperplane section $D=\{u=0\}\cap X$ is a cone over a smooth plane quintic $C$.
Let $\pi\colon\widetilde X\to X$ be the blow-up of its vertex, with exceptional divisor $E$.
The strict transform $i\colon S\hookrightarrow\widetilde X$ of $D$ is a $\PP^1$-bundle $q\colon S\to C$.
Since $S=\pi^*D-5E$, we have $S\cdot L=1-5=-4$ for every fibre $L$ of $q$.
The self-intersection formula gives
\[
  q_*i^*i_*q^*=-4\,\operatorname{id}_{H^1(C,\Q)}.
\]
Hence $i_*q^*$ identifies $H^1(C,\Q)(-1)$ with a Hodge substructure $U$ of $H^3(\widetilde X,\Q)\simeq H^3(X,\Q)$.

If $Y$ were Hodge generic, then $U^\perp$ would be $G_\M$-stable.
Since $H^{3,0}(X)\subset U^\perp_\C$, 
\[
  H^{2,1}(X)=\theta(T_{[X]}\M)H^{3,0}(X)\subseteq U^\perp_\C,
\]
contradicting $\dim U^{2,1}=g(C)=6$.

In fact, $Y$ is a $73$-dimensional maximal proper special subvariety of $\M$. But we omit the proof of this maximality since the above argument already shows that $Z$ is not maximal among the proper special subvarieties of $\M$.
  
\subsection{Two maximal loci through a family of sextics}\label{sec:sextic}
Let $\M$ be the moduli space of smooth sextic threefolds in $\PP(1,1,2,1,1)$ with level structure.
Quasismoothness forces the coefficient of $z^3$ to be nonzero, so the hypersurface avoids the unique singular point of the ambient space.
At the Fermat point
\[
  F=x^6+y^6+z^3+u^6+v^6,
\]
counting monomials in the Jacobian ring gives
\[
  (\dim E_j)_{j=0}^6=(3,8,20,24,24,16,8),\qquad \dim\M=\dim(R_F)_6=103.
\]

Consider the separated locus $Z=Z_6\subset\M$ defined by
\[
  D_6(x,y)+zC_4(x,y)+z^3+G_6(u,v)=0.
\]

By Propositions~\ref{prop:separated-wp} and~\ref{prop:separated-product},
  $Z$ is WP totally geodesic and generically finitely dominated by a product $B_1\times B_2$.
The two factors parametrize weighted plane sextics in $\PP(1,1,2)$ and configurations of six distinct points on $\PP^1$, respectively.
Thus $\dim Z=8+3=11$.

The locus $Z$ lies in two larger algebraic WP loci, $Z_2$ and $Z_3$.
By Proposition~\ref{prop:separated-wp},
\[
  \dim Z_2=3+20+24+8=55,\qquad \dim Z_3=3+24+8=35.
\]
At the chosen lift of the Fermat point, the marked branch of each $Z_k$ coincides with the $\mu_k$-fixed germ by equality of tangent spaces.
Since $\mu_2$ and $\mu_3$ generate $\mu_6$, we have $Z_2\cap Z_3=Z$ as germs on these branches.

\begin{proposition}\label{prop:examples-maximal}
\begin{enumerate}
  \item The separated locus $Z=Z_5$ introduced in Section~\ref{sec:quintic} is a maximal algebraic WP locus.

  \item For the separated locus $Z=Z_6$ defined in this section, the only maximal algebraic WP loci containing $Z$ are $Z_2$ and $Z_3$.
\end{enumerate}
\end{proposition}

\begin{proof}
\emph{Step~1. Smoothness.}
Fix any proper algebraic WP locus $Y\supseteq Z$.
Let $A$ be a branch of $Y$ passing through the Fermat point $o$.
We first prove that $A$ is smooth near $o$.

Let $T_oA$ be its Zariski tangent space at $o$. We define $W_{Y_{\sm}}$ of $Y_{\sm}$ as in Lemma~\ref{lem:normal} and restrict it on $A\cap Y_{\sm}$.
The extended local system is denoted by $W$ on $A$.
We have $\theta\Omega(T_oA)\subseteq W_o^{2,1}$ by a similar argument as in Lemma~\ref{lem:normal}.
Hence by \eqref{eq:LT} and Proposition~\ref{prop:main}, we have
\[
  \dim Y\leq\dim T_oA\leq\dim W_o^{2,1}=\dim Y.
\]
Thus $A$ is smooth at $o$ and $E_0\oplus E_d\subseteq T_oA=W_o^{2,1}$ by Proposition~\ref{prop:separated-wp} with $k=d$.

\smallskip\noindent
\emph{Step~2. Curvature and monomial division.}
Write $R=R_F$ at $o$.
For $b\in R_d$, let
\[
  m_b\colon R_d\longrightarrow R_{2d},\qquad a\longmapsto ab.
\]
By weighted residues \cite[\S~4.2 and proof of Theorem~4.3.2]{Dolgachev},
  $m_b$ identifies with the Higgs map $\theta_b\colon H_o^{2,1}\to H_o^{1,2}$ up to a scalar.

For $a,b,c\in T_oA$ and $\nu\in(T_oA)^\perp$, total geodesy gives $R_{\WP}(a,\bar b,c,\bar\nu)=0$.
The curvature formula \cite[Theorem~3.4]{LuSun} therefore yields
\[
  0=\langle m_a(c),m_b(\nu)\rangle =\langle m_b^*m_a(c),\nu\rangle.
\]
Consequently,
\begin{equation}\label{eq:triple}
  m_b^*m_a(c)\in T_oA\qquad(a,b,c\in T_oA).
\end{equation}

For $P\in R_{2d}$, define the antilinear operator
\[
  J_P\colon R_d\longrightarrow R_d,\qquad b\longmapsto m_b^*(P).
\]
By \eqref{eq:triple}, when $P=ac$ for some $a,c\in T_oA$, we have $J_P(T_oA)\subset T_oA$.

For $\alpha\in\Z_{\geq0}^5$, write $X^\alpha=x^{\alpha_1}y^{\alpha_2}z^{\alpha_3} u^{\alpha_4}v^{\alpha_5}$
  and assume that $\mathbf a=(1,1,e)$ and $\mathbf b=(1,1)$.
Since
\[
  R=\frac{\C[x,y,z,u,v]} {(x^{d-1},y^{d-1},z^{d/e-1},u^{d-1},v^{d-1})},
\]
the \textbf{standard monomial basis} of $R_\ell$, for $\ell=d,2d$, is
\[ \mathcal B_\ell= \left\{X^\alpha\ \middle|\ \begin{gathered}
  \alpha_1+\alpha_2+e\alpha_3+\alpha_4+\alpha_5=\ell,\\
  0\leq\alpha_i\leq d-2\ (i\ne3),\qquad 0\leq\alpha_3\leq d/e-2
\end{gathered}\right\}. \]
These monomials are orthogonal for the Hodge metric.
Thus, for $P\in\mathcal B_{2d}$ and $b\in\mathcal B_d$, we have
\begin{equation}\label{eq:monomial-division} J_P(b)= \begin{cases}
  \displaystyle\frac{\|P\|^2}{\|P/b\|^2}\,\frac{P}{b} & \text{if }b\mid P,\\[4pt]
  0 & \text{otherwise}.
\end{cases} \end{equation}
Every standard monomial $P$ of bidegree $(d,d)$ factors into monomials in $E_d$ and $E_0$.
Hence $J_P(T_oA)\subset T_oA$ for every such $P$.

\smallskip\noindent
\emph{Step~3. Moves within each $E_j$.}
Fix $0<j<d$.
Recall that $E_j$ is the component of bidegree $(j,d-j)$ in $R_d$.
A \textbf{move} replaces one factor of a standard monomial $c\in E_j$ according to one of the rules
\[
  x\longleftrightarrow y,\qquad u\longleftrightarrow v,\qquad z\longleftrightarrow x^iy^{e-i}\quad(0\leq i\leq e),
\]
provided that the resulting monomial $c'$ is standard.
One can directly check that
\begin{itemize}
  \item Each replacement preserves the weighted degree in each block, so $c'$ still has bidegree $(j,d-j)$ and belongs to $E_j$.
  \item For any two standard monomials $c,c'\in E_j$, there exists a finite sequence of moves such that applying them successively to $c$ yields $c'$.
  \item For any two standard monomials $c,c'\in E_j$ related by a single move,
    there exists a standard monomial $t\in E_{d-j}$ such that $ct,c't\in\mathcal B_{2d}$ and
    \[
      (J_{c't}\circ J_{ct})(T_oA)\subseteq T_oA,\qquad (J_{c't}\circ J_{ct})(c)\in\C^\times c'.
    \]
\end{itemize}

\smallskip\noindent
\emph{Step~4. Decomposition of $T_oA$.}
We claim that $T_oA$ is a direct sum of some of the $E_j$ and that $E_j\subseteq T_oA$ implies $E_{d-j}\subseteq T_oA$.
Put
\[
  \Lambda_j:=\{\alpha\in\Z_{\geq0}^5\mid X^\alpha\in\mathcal B_d\cap E_j\}.
\]
Since $E_0\oplus E_d\subseteq T_oA$, it suffices to consider a nonzero vector
\[
  \xi=\sum_\beta\lambda_\beta X^\beta \in T_oA\cap\bigoplus_{0<j<d}E_j.
\]
Choose $\alpha\in\Lambda_j$ with $\lambda_\alpha\ne0$ and $j$ maximal.

By Step~3 and reversibility of the moves, there is a sequence
\[
  c_0=X^\alpha,\ c_1,\ldots,c_N=c_0,\qquad \{c_0,\ldots,c_N\}=\mathcal B_d\cap E_j,
\]
such that consecutive monomials differ by a single move.
For each $1\leq i\leq N$, choose $t_i$ as in Step~3 for the move $c_{i-1}\mapsto c_i$ and define
\[
  \Psi_0=\operatorname{id}_{R_d},\qquad \Psi_i=J_{c_it_i}\circ J_{c_{i-1}t_i}\circ\Psi_{i-1}.
\]
Each $\Psi_i$ is linear and preserves $T_oA$.
Writing $c_i=X^{\alpha^{(i)}}$, we obtain by induction from Step~3
\[
  \Psi_i(X^\alpha)\in\C^\times X^{\alpha^{(i)}},\qquad \Psi_i(X^\beta)\in\C^\times X^{\alpha^{(i)}+\beta-\alpha} \quad\text{if }\Psi_i(X^\beta)\ne0.
\]

Suppose $\beta\in\Lambda_\ell$ satisfies $\lambda_\beta\ne0$ and $\Psi_N(X^\beta)\ne0$.
Then $\Psi_i(X^\beta)\ne0$ for every $i$, whence
\[
  \Lambda_j+(\beta-\alpha)\subseteq\Lambda_\ell.
\]
For each $r=1,2,3$ we have $\min_{\gamma\in\Lambda_j}\gamma_r=0$.
Indeed, for $j\leq d-2$ we may use the ternary parts $x^j,y^j$, and for $j=d-1$ we may use $zy^3,zx^3,x^{d-2}y$.
Thus $\beta_r\geq\alpha_r$ for $r=1,2,3$, and
\[
  \ell-j=(\beta_1-\alpha_1)+(\beta_2-\alpha_2) +e(\beta_3-\alpha_3)\geq0.
\]
By maximality of $j$, we have $\ell=j$.
Hence
\[
  \Lambda_j+(\beta-\alpha)\subseteq\Lambda_j.
\]
Since $\Lambda_j$ is finite and nonempty, $\beta=\alpha$.
It follows that
\[
  \Psi_N(\xi)=\lambda_\alpha\Psi_N(X^\alpha) \in\C^\times X^\alpha,
\]
so $X^\alpha\in T_oA$.

Applying the operators $\Psi_i$ to $X^\alpha$ gives $E_j\subseteq T_oA$.
Moreover,
\[
  J_{c_0t_1}(c_0)\in\C^\times t_1,\qquad t_1\in E_{d-j}.
\]
By Step~3, $E_{d-j}\subseteq T_oA$ as well.
Subtracting the components in these summands and repeating the argument proves the claim.

\smallskip\noindent
\emph{Step~5. The subgroup of indices and maximality.}
Put
\[
  I_A:=\{j\bmod d\mid 0\leq j\leq d,\ E_j\subseteq T_oA\} \subseteq\Z/d\Z.
\]
By Step~4, $I_A$ contains $0$ and $d-j\in I_A$ if $j\in I_A$.
For $1\leq j,k<d$ in $I_A$ with $s=j+k>d$, we have $j,k\geq2$.
The standard monomial
\[
  P=\underbrace{(x^{j-2}z^{2/e}u^{d-j})}_{\in E_j} \underbrace{(x^{d-j}y^{s-d}v^{d-k})}_{\in E_k}
\]
is divisible by $b=x^{d-2}z^{2/e}\in E_d$.
By \eqref{eq:triple} and \eqref{eq:monomial-division},
\[
  0\ne P/b=y^{s-d}u^{d-j}v^{d-k}\in T_oA\cap E_{s-d}.
\]
Thus $s-d\in I_A$ by Step~4.
Similarly, if $s<d$, we also have $s\in I_A$.
Hence $I_A$ is a subgroup of $\Z/d\Z$.
Since $\dim T_oA=\dim Y<\dim\M$, we have $I_A\subsetneq \Z/d\Z$.
Consequently, for some divisor $k>1$ of $d$,
\begin{equation}\label{eq:tangent-classification}
  T_oA=\bigoplus_{\substack{0\leq j\leq d\\ k\mid j}}E_j.
\end{equation}

\smallskip\noindent
\emph{(i) Quintics.}
For $d=5$, apply \eqref{eq:tangent-classification} to $Z_5$.
We get the desired maximality.

\smallskip\noindent
\emph{(ii) Sextics.}
For $d=6$, apply \eqref{eq:tangent-classification} to $Z_6$, $Z_3$ and $Z_2$.
Hence $Z_2,Z_3$ are maximal and $Z_6\subset Z_2\cap Z_3$.
\end{proof}

\subsection{A type IV domain in the moduli of octics}
\label{sec:octic}

Let $\M$ be the moduli space of polarized Calabi--Yau threefolds containing the crepant resolutions of quasismooth octics in $\PP(1,1,2,2,2)$.
At the Fermat point
\[
  F=x^8+y^8+z^4+u^4+v^4,
\]
counting monomials in the Jacobian ring gives
\[
  (\dim E_{2j})_{j=0}^4=(1,8,27,30,17),\qquad \dim(R_F)_8=83.
\]
The singular locus of $X_F$ is a smooth plane quartic $C_F=X_F\cap\{x=y=0\}$ of genus three, along which $X_F$ has transverse $A_1$ singularities.
Blowing up $C_F$ gives a crepant resolution in families, with an additional summand $H^1(C_F,\Q)(-1)$ in the middle cohomology.
Hence
\[
  \dim\M=\dim(R_F)_8+g(C_F)=83+3=86.
\]

Consider the separated locus $Z=Z_8\subset\M$ defined by
\[
  f_8(x,y,z)=g_4(u,v),
\]
where $f_8$ has weighted degree $8$ and $g_4$ is a square-free binary quartic.

By Propositions~\ref{prop:separated-wp} and~\ref{prop:separated-product},
  $Z$ is WP totally geodesic and generically finitely dominated by a product $B_1\times B_2$.
The two factors parametrize weighted plane octics in $\PP(1,1,2)$ and configurations of four distinct points on $\PP^1$, respectively.
Thus $\dim Z=17+1=18$.
Since $|\mathbf a|=|\mathbf b|=4$, the local model near a general point is
\[
  D_{\mathrm{IV},17}\times\mathbb H.
\]

By Proposition~\ref{prop:separated-wp}, $Z$ is contained in a larger algebraic WP locus $Z_4$ with
\[
  \dim Z_4=1+27+17=45.
\]

\subsection{Logarithmic deformations in degree 100}
\label{sec:opposite}

Let $\M$ be the moduli space of polarized Calabi--Yau threefolds containing the crepant
  resolutions of quasismooth hypersurfaces of degree $100$ in $\PP(14,16,20,25,25)$.
We choose an equivariant simultaneous crepant resolution with an invariant relative polarization (cf.~\cite[\S\S~2--3]{ChenTseng}).

Counting monomials in the Jacobian ring gives $\dim(R_F)_{100}=5$.
The only positive-genus singular stratum is the elliptic curve $C_F=X_F\cap\{u=v=0\}$.
By the crepant comparison \cite[Theorem~1.5]{Yasuda}, the exceptional contribution to the middle cohomology
  is $H^1(C_F,\Q)(-1)$, realized in families by the Gysin map from the exceptional divisor.
Hence
\[
  \dim\M=\dim(R_F)_{100}+g(C_F)=5+1=6.
\]

Consider the separated locus $Z=Z_{100}\subset\M$ defined by
\[
  z^5+y^5z+x^6y+\lambda x^2y^2z^2 +uv(u-v)(u-tv)=0,
\]
where we restrict to the quasismooth locus.
The only nonzero summands in \eqref{eq:separated-ring} are $E_0,E_{50},E_{100}$, with
\[
  (\dim E_0,\dim E_{50},\dim E_{100})=(1,3,1).
\]

By Propositions~\ref{prop:separated-wp} and~\ref{prop:separated-product},
  $Z$ is WP totally geodesic and generically finitely dominated by a product of curves $B_1\times B_2$.
The two factors correspond to varying $\lambda$ and $t$, respectively.
Thus $\dim Z=2$.
Since $|\mathbf a|=|\mathbf b|=50$ and $D_{\mathrm{IV},1}\simeq\mathbb H$, the local model near a general point is
\[
  \mathbb H\times\mathbb H.
\]

By Proposition~\ref{prop:separated-wp}, the locus $Z_1$ is a WP totally geodesic hypersurface in $\M$.
In particular, $Z$ is contained in a maximal algebraic WP locus
\[
  Z\subsetneq Z_1\subsetneq\M.
\]

\smallskip\noindent
\emph{The bi-Hom scheme and unobstructedness.}
We show that the two families of slices of $Z$ give rise to a bi-Hom scheme $H_1^\circ\times H_2^\circ$ as in Section~\ref{sec:deform}, with
\[
  Z=\zar{\gamma(H_1^\circ\times H_2^\circ)}.
\]
We also verify the unobstructedness and completeness of general slices in either direction,
  using the notation of Section~\ref{sec:deform} (cf.~\cite[Conjecture~5.1.1]{CHSZ}).

Let $i\colon C\to\M$ be a general slice and fix a nonzero tangent vector $\xi$ at a general point of $C$.
We claim that
\begin{equation}\label{eq:slice-rank}
  \theta_\xi^j\Omega\ne0,\qquad \rk(\theta_\xi^j|_{H^{2,1}})=1
\end{equation}
for $j=1$ on the $t$-slice and $j=2$ on the $\lambda$-slice.
Indeed, $\partial_tg$ generates the binary socle and the exceptional summand is constant along the $t$-slice.
For the $\lambda$-slice, the assertion follows from the perfect pairing on $(R_f)_{100}$ and $\dim H^{0,3}=1$.

Let $H$ be a resolution of an irreducible component of $\operatorname{Mor}(C,\M)$ containing $[i]$.
By Lemma~\ref{lem:orbit} and \cite[Proposition~3]{VZ}, the subvariation generated by the top Hodge line over $C\times H$ decomposes as $\W_1\boxtimes\W_2$.
Writing $L_i,N_i$ for the highest Hodge bundles and those immediately below them, respectively, we have
\[
  \dim H\leq\rk N_2 \leq\rk(\theta_\xi^j|_{H^{2,1}})=1.
\]
Indeed, the first inequality follows from local Torelli.
The second follows since $\theta_\xi^j$ acts only on the first factor and is injective on $L_1\otimes N_2$ by \eqref{eq:slice-rank}.

Applying this argument successively to the two factors in the bi-Hom construction \cite[\S~4.2.9]{CHSZ}, we obtain
\[
  \dim H_1^\circ=\dim H_2^\circ=1.
\]
At each step the opposite parameter curve dominates the corresponding Hom component.
Thus the bi-evaluation image has Zariski closure $Z$.

Finally, consider the log Hom scheme $\cH_i$ of \eqref{eq:Hom} for a smooth compactification of either slice.
By the $k=0$ comparison in the proof of Proposition~\ref{prop:smooth} and the fixed-part theorem,
  $(i^*\overline\theta)(v)$ is induced by a flat endomorphism of type $(-1,1)$ for every $v\in T_{[i]}\cH_i$.
It therefore commutes with $\theta_\xi$ and its adjoint.
Since $(\theta_\xi^*)^j\theta_\xi^j\Omega \in\C^\times\Omega$, parallelism and local Torelli give
\[
  \dim T_{[i]}\cH_i \leq\rk(\theta_\xi^j|_{H^{2,1}})=1.
\]
After shrinking the opposite parameter curve, its variation preserves the boundary multiplicities and gives a deformation with nonzero tangent.
Hence $\cH_i$ is smooth of dimension one at $[i]$, and the opposite parameter gives a complete local family.

This example shows that the Zariski closure of the bi-evaluation image of an unobstructed bi-Hom scheme need not be a maximal algebraic WP locus.

\appendix

\section{The weight-three dichotomy}\label{sec:classification}

For moduli spaces of polarized Calabi--Yau threefolds, the period map and the generic Mumford--Tate group exhibit the following dichotomy.

\begin{proposition}\label{prop:classification}
Let $\M$ be a positive-dimensional component of the moduli space of polarized Calabi--Yau threefolds,
  and $D_\M=H_\M(\R)^+\cdot x_\M\subset D_{G_\M}$ be its weak period domain.
Then exactly one of the following cases holds.
\begin{enumerate}
  \item\label{case:sp} $H_\M=\Sp(V_\Q,Q)$, and $D_\M$ is the full weight-three period domain.
  \item\label{case:herm} $D_\M$ is an $m$-dimensional Hermitian symmetric domain of noncompact type.
    The period map is locally biholomorphic and the WP metric is induced by an invariant symmetric metric on $D_\M$.
\end{enumerate}
In case~\textup{(ii)}, after a finite \'etale cover $r\colon\M'\to\M$, the period map induces an algebraic \'etale quasi-finite morphism
\begin{equation}\label{eq:arithmap}
  p\colon\M'\longrightarrow\Gamma_\M\backslash D_\M
\end{equation}
for a neat arithmetic subgroup $\Gamma_\M\subset H_\M(\Q)\cap H_\M(\R)^+$.
\end{proposition}

\begin{proof}
Fix a fibre and write $V_j=H^{3-j,j}$, $L=V_0=\C\Omega$, $\gh_j=\Lie(H_{\M,\C})^{j,-j}$, and let $W=W_\M$ denote the period span.
Local Torelli and Lemma~\ref{lem:orbit} give
\begin{equation}\label{eq:allfirst}
  \gh_{-1}\Omega=V_1,\qquad V_0\oplus V_1\subset W, \qquad W+\overline W=V_\C .
\end{equation}
Here $\dim V_1=m$ and $Q$ pairs $V_j$ perfectly with $V_{3-j}$.
The flat Hermitian form $h$ has signs $+,-,+,-$ on these four summands in order.

\smallskip\noindent
\emph{Step 1. The two lowest degrees.}
If $\gh_{-2}\ne0$, choose $0\ne A\in\gh_{-2}$.
The only possibly nonzero blocks of $A$ are $V_0\to V_2$ and $V_1\to V_3$.
By the symplectic condition, the two blocks determine one another, so $A\Omega\ne0$.
Choose $X\in\gh_{-1}$ with $Q(A\Omega,X\Omega)\ne0$.
Then
\[
  Q([A,X]\Omega,\Omega)=2Q(A\Omega,X\Omega)\ne0.
\]
In particular, $\gh_{-2}\ne0$ implies $\gh_{-3}\ne0$.

Suppose $\gh_{-3}\ne0$.
For $0\ne e\in V_3$ we have
\[
  \gh_{-3}=\C T_e,
\]
where $T_e(v)=Q(v,e)e$.
As $T_e\Omega\ne0$, the irreducible modules $W$ and $\overline W$ both contain $e$.
By \eqref{eq:allfirst}, $W=\overline W=V_\C$.

Put $\mathcal P=H_\M(\C)e$.
The orbit spans $V_\C$ by irreducibility, and for every $u\in\mathcal P$, $T_u\in\Lie(H_{\M,\C})$.
Direct calculation gives
\[
  [T_v,T_u](x)=Q(u,v)\bigl(Q(x,u)v+Q(x,v)u\bigr).
\]
Since $H_{\M,\C}$ is connected and $\mathcal P$ spans $V_\C$, the pairs $(u,v)$ with $Q(u,v)\ne0$ are Zariski dense in $\mathcal P\times\mathcal P$.
Consequently $\Lie(H_{\M,\C})$ contains all symmetric products $u\odot v$ under the identification
\[
  \operatorname{Sym}^2 V_\C\simeq\mathfrak{sp}(V_\C,Q).
\]
These products span the right-hand side.
This proves \textup{(i)}.

\smallskip\noindent
\emph{Step 2. The three-term grading.}
Otherwise $\gh_{-2}=\gh_{-3}=0$.
Complex conjugation gives
\[
  \Lie(H_{\M,\C})=\gh_{-1}\oplus\gh_0\oplus\gh_1,\qquad [\gh_{-1},\gh_{-1}]=0 .
\]
We claim that evaluation at $\Omega$ is injective on $\gh_{-1}$.
Indeed, if $X\Omega=0$, commutativity and the enveloping algebra description in Lemma~\ref{lem:orbit} give
\[
  XW=X\mathcal U(\gh_{-1})\Omega=0 .
\]
When $W\ne V_\C$, irreducibility and \eqref{eq:allfirst} give $W=V_0\oplus V_1$ and $\overline W=V_2\oplus V_3$.
These two invariant spaces are in perfect duality under $Q$, so $X\overline W=0$ as well.
We have proved the isomorphism
\begin{equation}\label{eq:hermdim}
  \gh_{-1}\iso V_1,\qquad X\longmapsto X\Omega .
\end{equation}

The Weil operator induces a Cartan involution of $H_\M(\R)$ by polarization.
Its complexified eigenspaces are $\gh_0$ and $\gh_{-1}\oplus\gh_1$.
There are no compact simple factors.
Indeed, such a factor would lie in $\gh_{0}$ and commute with $\gh_{-1}$.
Its semisimple Lie algebra kills $L$ and hence $W$.
By complex conjugation, it also annihilates $\overline W$.
This contradicts faithfulness.

Thus the stabilizer of the Hodge flag is maximal compact up to components,
  and the Hodge circle defines the invariant complex structure on the symmetric space \cite[Chs.~IV and VIII]{Helgason}.
In particular
\[
  T^{1,0}_{F^\bullet}D_\M=\gh_{-1},\qquad \dim D_\M=m .
\]
By \eqref{eq:LT} the period map is locally biholomorphic.
Formula~\eqref{eq:metric} gives an invariant K\"ahler metric, which is a positive multiple of the symmetric metric on each irreducible factor.
This proves \textup{(ii)}.
The cases are disjoint since the full symplectic algebra has a nonzero degree $-3$ part.

\smallskip\noindent
\emph{Step 3. The arithmetic target.}
Since $H_\M\triangleleft G_\M^{\der}$, conjugation induces a projection $\pi\colon G_\M\to H_\M^{\mathrm{ad}}$.
Fixing the complementary periods, we identify the weak period domain with the orbit
\[
  D_\M=H_\M^{\mathrm{ad}}(\R)^+\cdot x_{H_\M},\qquad x_{H_\M}=\pi_\R\circ x_\M\colon\mathbb S\longrightarrow H_{\M,\R}^{\mathrm{ad}} .
\]
The weight of $x_{H_\M}$ is trivial.
By Step~2, conjugation by $x_{H_\M}(i)$ is a Cartan involution and $H_{\M,\R}$ has no compact simple factor.
Thus $x_{H_\M}$ projects nontrivially to every simple factor.
The three-term grading of $\Lie(H_{\M,\C})$ now shows that $(H_\M^{\mathrm{ad}},D_\M)$ is a connected Shimura datum by Definition~\ref{def:data}.

After a finite \'etale cover the monodromy lies in
\[
  \Gamma_{G_\M}\cap H_\M(\R)^+\cap\operatorname{GL}(V_\Z).
\]
This group is an arithmetic lattice \cite{BorelHC}.
Fix a neat congruence subgroup $\Gamma_{H_\M^{\mathrm{ad}}}\subset H_\M^{\mathrm{ad}}(\Q)$ preserving $D_\M$.
Since $H_\M\to H_\M^{\mathrm{ad}}$ is a central isogeny, we may choose a neat finite-index subgroup
  $\Gamma_\M$ of the lattice $\Gamma_{G_\M}\cap H_\M(\R)^+\cap\operatorname{GL}(V_\Z)$ such that
\[
  \pi(\Gamma_\M)\subset\Gamma_{H_\M^{\mathrm{ad}}},\qquad [\Gamma_{H_\M^{\mathrm{ad}}}:\pi(\Gamma_\M)]<\infty .
\]
The connected cover corresponding to the inverse image of $\Gamma_\M$ under monodromy is algebraic by the Riemann existence theorem.
The target of \eqref{eq:arithmap} admits a finite \'etale map to the connected Shimura variety
\[
  \Gamma_\M\backslash D_\M\longrightarrow X_{H_\M^{\mathrm{ad}}}=\Gamma_{H_\M^{\mathrm{ad}}}\backslash D_\M .
\]
The quotient in \eqref{eq:arithmap} is quasi-projective by \cite{BailyBorel}, and $p$ is algebraic by \cite{BorelExtension}.
An algebraic local biholomorphism is \'etale and quasi-finite.
\end{proof}

\begin{remark}
In case~\textup{(ii)} of Proposition~\ref{prop:classification},
  the equality $\dim D_\M=h^{2,1}$ shows that the corresponding Hermitian VHS of Calabi--Yau type is maximal.
For the classification of such VHS, see \cite[Corollary~2.29 and Remark~2.30]{FL}.
\end{remark}

\end{document}